\documentclass[11pt, a4paper, reqno, english]{amsart}

\usepackage[a4paper, inner=2.5cm, outer=2.5cm, top=3.5cm, headsep=1cm, bottom=2.5cm]{geometry}
\usepackage{amssymb}
\usepackage{mathtools}
\usepackage[hidelinks]{hyperref}
\usepackage{tikz-cd}
\usepackage{cleveref}

\theoremstyle{plain}
\newtheorem{theorem}{Theorem}
\newtheorem{proposition}[theorem]{Proposition}
\newtheorem{lemma}[theorem]{Lemma}
\newtheorem{corollary}[theorem]{Corollary}

\theoremstyle{remark}
\newtheorem{remark}[theorem]{Remark}

\numberwithin{equation}{section}
\numberwithin{theorem}{section}

\newcommand{\OO}{\mathcal{O}}
\newcommand{\GG}{\mathbb{G}}
\newcommand\Ga{\GG_\mathrm{a}}
\newcommand\Gm{\GG_\mathrm{m}}
\newcommand\GmZ{\GG_{\mathrm{m},\ZZ}}
\newcommand{\AAA}{\mathbb{A}} 
\newcommand{\ee}{\mathbf{e}} 

\DeclareMathOperator{\Pic}{Pic}
\DeclareMathOperator{\Spec}{Spec}
\DeclareMathOperator{\Proj}{Proj}
\DeclareMathOperator{\vol}{vol}
\DeclareMathOperator{\Eff}{Eff}
\DeclareMathOperator{\Bl}{Bl}
\DeclareMathOperator{\Cox}{Cox}
\DeclareMathOperator\supp{supp}
\DeclareMathOperator{\Top}{Top}
\DeclareMathOperator{\codim}{codim}

\newcommand{\tS}{{\widetilde S}}
\newcommand{\tSS}{\widetilde{\mathcal{S}}}
\newcommand\dd{\,\mathrm{d}}

\newcommand\Kbar{{\overline{K}}}
\newcommand\sums[1]{\sum_{\substack{#1}}}
\newcommand\prods[1]{\prod_{\substack{#1}}}
\newcommand\ints[1]{\int_{\substack{#1}}}
\newcommand\sups[1]{\sup_{\substack{#1}}}
\newcommand\legendre[2]{\left(\frac{#1}{#2}\right)}
\newcommand\bigwhere[2]{\left\{#1:\begin{aligned}#2\end{aligned}\right\}}

\DeclareMathOperator{\mymod}{mod}
\newcommand{\smod}[1]{\ensuremath{\;\left(\mymod\, #1\right)}}
\newcommand{\smods}[1]{\ensuremath{\;\left(#1\right)}}
\newcommand{\congr}[3]{{#1} \equiv {#2} \smod{#3}}
\newcommand{\congrs}[3]{{#1} \equiv {#2} \smods{#3}}
\newcommand\indicator[1]{\mathbf{1}_{\{#1\}}}
\newcommand\indsquare[2]{\indicator{\congrs{#1}{1}{#2}}}

\newcommand\bfr{{\mathfrak{b}}}
\newcommand\afr{{\mathfrak{a}}}
\newcommand\p{{\mathfrak{p}}}
\newcommand{\CC}{\mathbb{C}}
\newcommand{\QQ}{\mathbb{Q}}
\newcommand{\Qbar}{\overline{\QQ}}
\newcommand{\ZZ}{\mathbb{Z}}
\newcommand{\RR}{\mathbb{R}}
\newcommand{\PP}{\mathbb{P}}
\newcommand\Y{\mathcal{Y}}
\newcommand{\Ybar}{\overline Y}
\newcommand\R{\mathcal{R}}
\newcommand\E{\mathcal{E}}
\newcommand\F{\mathcal{F}}
\newcommand{\hcal}{\mathcal{H}}
\newcommand\bE{\bar E}

\begin{document}

\title[Rational points of bounded height on a del Pezzo surface of degree one]
{Rational points of bounded height on\\a del Pezzo surface of degree one}

\author[D.~Colpo]{Davide Colpo}

\address{Leibniz Universit\"at Hannover, Institut f\"ur Algebra, Zahlentheorie und Diskrete
  Mathematik, Welfengarten 1, 30167 Hannover, Germany}
  
\email{colpo@math.uni-hannover.de}

\author[U.~Derenthal]{Ulrich Derenthal} 

\address{Leibniz Universit\"at Hannover, Institut f\"ur Algebra, Zahlentheorie und Diskrete
  Mathematik, Welfengarten 1, 30167 Hannover, Germany}
  
\email{derenthal@math.uni-hannover.de}

\author[D.~Hwang]{DongSeon Hwang} 

\address{Center for Complex Geometry, Institute for Basic Science (IBS), 55 Expo-ro, Yuseong-gu, Daejeon, 34126, Republic of Korea}

\email{dshwang@ibs.re.kr}

\date{December 14, 2026}


\setcounter{tocdepth}{1}

\begin{abstract}
  We prove an asymptotic formula, with a power-saving error term, for the number of rational points of bounded height on a del Pezzo surface of degree one and Cartier index two, with one $A_4$- and one $K_5$-singularity. This agrees with the versions of Manin's conjecture by Batyrev--Manin and Batyrev--Tschinkel.
\end{abstract}

\maketitle

\tableofcontents

\section{Introduction}

\subsection{Manin's conjecture for del Pezzo surfaces of low degree}

Manin's conjecture and its generalizations predict the asymptotic behavior of the number of rational points of bounded anticanonical height on (almost) Fano varieties over number fields \cite{FMT89,BM90,Pey95,BT98,LST22}. One of Manin's starting points was numerical data on the distribution of rational points on a smooth cubic surface \cite[Appendix]{FMT89}.

While Manin's conjecture is now known for all smooth del Pezzo surfaces of degree at least six \cite{BT98toric}, many smooth cases of degree five \cite{Bre02,BF04,BD25,HBL25}, and one example in degree four \cite{BB11}, it remains open in smooth cases of degree at most three.

For del Pezzo surfaces with $ADE$-singularities, we have results in many cases of degree four (see \cite{BBP12} for one important family, of type $2A_1$), some cases of degree three (see \cite{BBD07} for the first nontoric example, of type $E_6$), and one case of degree two (of type $E_7$, see \cite{BB13}). Recently, Woo proved an asymptotic formula for certain \emph{integral} points of bounded height on a family of del Pezzo surfaces of degree one of singularity type $2D_4$ \cite{Woo25}. However, Manin's conjecture for rational points remains open for $ADE$-cases of degree one.

Here, we start the investigation of rational points of bounded height on a class of singular del Pezzo surfaces whose arithmetic behavior has apparently not been considered yet, namely those of Gorenstein index two with log terminal singularities. Over $\CC$, these surfaces were classified by Alexeev and Nikulin \cite{AN88,AN06}. Giving further evidence to the general picture that cases with ``worse'' singularities may be more accessible than those with ``milder'' singularities, we are for the first time able to prove an asymptotic formula for rational points of bounded anticanonical height on a nontoric del Pezzo surface of degree one. Our work should serve as a blueprint for the treatment of other examples in the Alexeev--Nikulin classification.

\subsection{The main result}

Let $S \subset \PP(3,2,1,1)$ be the surface defined over $\QQ$ by the equation
\begin{equation}\label{eq:equation_of_surface}
  x_0^2+x_0x_1x_3+x_2^5x_3=0
\end{equation}
of weighted degree $6$. It has precisely two singularities: a $K_5$-singularity at $[0:1:0:0]$ and an $A_4$-singularity at $[0:0:0:1]$ (see \Cref{lem:singularities}). Up to isomorphism over $\QQ$, it is the unique split del Pezzo surface of degree one of type $K_5+A_4$ (type $44$ in the Alexeev--Nikulin classification \cite[Table~3]{AN06}; see \Cref{rem:unique}).

Since $-6K_S = \OO_S(6)$, an anticanonical height function is defined by
\begin{equation}\label{eq:height}
  H([x_0:x_1:x_2:x_3])\coloneq \left(\frac{\max\{|x_0^2|,|x_1^3|,|x_2^6|,|x_3^6|\}}{\gcd(x_0^2,x_1^3,x_2^6,x_3^6)}\right)^{1/6}
\end{equation}
for rational points represented by integral coordinates. We observe that each of the curves 
\begin{equation}\label{eq:lines}
  L_1\coloneq \{x_0=x_3=0\},\quad 
  L_2\coloneq \{x_0=x_2=0\}, \quad 
  L_3\coloneq \{x_0+x_1x_3=x_2=0\}
\end{equation}
(corresponding to the three $(-1)$-curves on the minimal desingularization $\tS \to S$) contains $\asymp B^4$ rational points of height $\le B$ (see \Cref{lem:points_on_lines}). The contribution of these curves dominates the total number of rational points of bounded height. Therefore, we count rational points on
\begin{equation}\label{eq:U}
  U\coloneq S \setminus (L_1\cup L_2 \cup L_3),
\end{equation}
using the counting function
\begin{equation*}
    N_{U,H}(B)\coloneq  \#\{x \in U(\QQ) : H(x) \le B\}.
\end{equation*}

The rational map
\begin{equation}\label{eq:projection_to_P1}
    \phi':S \dashrightarrow \PP^1_\QQ,\quad [x_0:x_1:x_2:x_3] \mapsto [x_3:x_2]
\end{equation}
is defined outside the $K_5$-singularity. The closures of the fibers over $[0:1]$ and $[1:0]$ are $2L_1$ and $L_2+L_3$, respectively. After resolving the indeterminacy by passing to the minimal desingularization, the fiber over every other point $y \in \PP^1(\QQ)$ is isomorphic to a projective line, containing $\sim c_yB^2$ rational points of height $\le B$, with certain explicit constants $c_y$. Our main result is

\begin{theorem}\label{thm:main}
  Let $U \subset S$ be as above.  Then
  \begin{equation*}
    N_{U,H}(B) = \left(\sum_{y \in \PP^1(\QQ) \setminus \{[0:1],[1:0]\}} c_y\right) B^2 + O_\epsilon(B^{2-1/369+\epsilon}).
  \end{equation*}
  Here,
  \begin{equation*}
    c_y = \frac{1}{2}\omega_{\infty,y}\prod_p\left(1-\frac 1 p\right)\omega_{p,y},
  \end{equation*}
  where, for $y=[y_0:y_1]$ with coprime $y_0,y_1\in \ZZ_{\ne 0}$, the real density is
  \begin{equation*}
      \omega_{\infty,y} = \vol\{(z_0,z_1) \in \RR^2 : |y_0y_1^{10/3}z_0^{1/3}z_1^{5/3}|,|y_0z_0^2+y_1^5z_1^2|,|y_0y_1^2z_0z_1|,|y_0^3z_0z_1| \le 1\}
  \end{equation*}
  and, with $F$ the squarefree part of $y_0y_1$ in the Legendre symbol $\legendre{-F}{p}$, the $p$-adic densities are
  \begin{equation*}
    \omega_{p,y} \!=\!
    \begin{cases}
      1+\frac{1}{p}, & v_p(y_0)=v_p(y_1)=0,\\
      1+\frac 1 p +5b\left(1-\frac 1 p\right), & v_p(y_0)=0,v_p(y_1)=b>0,\\
      2p^a, & v_p(y_0)=2a+1>0,v_p(y_1)=0,\\
      p^a\left(1+\frac 1 p+a\left(1-\frac 1 p\right)\left(\legendre{-F}{p}+1\right)\right),
      & v_p(y_0)=2a>0, v_p(y_1)=0,p\ne 2,\\
      2^a(2a-\indicator{a\ge 2}),& v_p(y_0)=2a>0,v_p(y_1)=0,p=2,
      \congrs{-F}{1}{8},\\
      2^a(2+\indicator{a\ge 2}),& v_p(y_0)=2a>0,v_p(y_1)=0,p=2,
      \congrs{-F}{5}{8},\\
       2^{a+1}, & v_p(y_0)=2a>0,v_p(y_1)=0,p=2,
      \congrs{-F}{3}{4}.\\
   \end{cases}
  \end{equation*}
  This agrees with the conjectures of Batyrev--Manin \cite{BM90} and Batyrev--Tschinkel \cite{BT98}.
\end{theorem}

Since our surface $S$ and its minimal desingularization $\tS$ are not equivariant compactifications of two-dimensional algebraic groups (see \Cref{rem:compactification}), this result does not follow from previous work on Manin's conjecture such as \cite{BT98toric,CT02}, and $S$ is apparently not treatable by that harmonic analysis approach to Manin's conjecture.

\subsection{Method and outline of the proof}

In \Cref{sec:geometry}, we investigate the geometry of $S$ and its desingularization $\tS$. In degree one, smooth del Pezzo surfaces and minimal desingularizations of del Pezzo surfaces with $ADE$-singularities are blow-ups of $\PP^2$ in eight points (and hence of Picard number $9$) over algebraically closed fields. Here, however, $\tS$ is an iterated blow-up of $\PP^2$ in nine points (and hence of Picard number $10$). Using the methods of \cite{Der14,DHHKL15,HKL16}, we determine its universal torsor, which is an open subset of the hypersurface in $\AAA^{13}$ defined by the Cox ring relation
\begin{equation}\label{eq:Cox_relation}
    t_1t_8t_9^3t_{10}^5t_{11}^2+t_3t_5^5t_6^3t_7t_{12}^2+t_4t_{13}=0.
\end{equation}

In \Cref{sec:UT}, we determine a parameterization of rational points on $S$ using a universal torsor \cite{CTS87} of $\tS$. We construct a $\ZZ$-model of our universal torsor by implementing and refining the method of Frei and Pieropan \cite[\S 2--4]{FP16}. After lifting our height function to the torsor, a crucial step is to show that it is equivalent (up to bounded factors) to the height $\hcal$ defined by the ``extremal'' anticanonical monomials (see \Cref{prop:height}).

In \Cref{sec:expected}, we make the predicted asymptotic formula explicit. Since the desingularization $\pi \colon \tS \to S$ is not crepant (i.e., $\pi^*(-K_S)$ does not agree with the anticanonical class $-K_\tS$, unlike in the case of $ADE$-singularities), the relevant version of Manin's conjecture is the one in \cite[Conjecture~C']{BM90} and \cite[\S 3.5]{BT98}; here, we are in the \emph{moving case} with respect to the Iitaka fibration $\phi\colon \tS\to\PP^1_\QQ$ extending the rational map $\phi'\circ\pi$, with $\phi'$ as in \eqref{eq:projection_to_P1}. Note that the formula for the $p$-adic factors $\omega_{p,y}$ depends not only on $p$, but also on the arithmetic of $y=[y_0:y_1]$, which might be unexpected for a split del Pezzo surface.

In \Cref{sec:counting}, we solve the counting problem on the universal torsor. This must be done in a way that controls the total error terms from all fibers of our fibration \eqref{eq:projection_to_P1} uniformly. We chose our example so that this analytic part of the proof is elementary and fairly straightforward once we organize it correctly (in particular with the right order of summation and using the new height $\hcal$ for the error terms). Roughly, for the first two summations, we fix the torsor coordinates $t_1,\dots,t_{10}$, treating $t_{13}$ as a dependent variable giving rise to a congruence condition  (modulo its coefficient $t_4$) on $t_{11},t_{12}$, and summing first over $t_{12}$ and then over $t_{11}$. Here, the fact that both $t_{11}$ and $t_{12}$ appear quadratically in the torsor equation \eqref{eq:Cox_relation} leads to our complicated $p$-adic factors in the main term, especially for $p=2$. Finally, unlike in the $ADE$-cases, the summations over $t_1,\dots,t_{10}$ are not approximated by integrals, but are transformed (without further error terms) into a sum over the base $\PP^1_\QQ$ of our fibration $\tS \to \PP^1_\QQ$.

\subsection{Notation and conventions}

The squarefree part of a nonzero integer $n$ is the unique squarefree $F\in\ZZ$ such that there exists $r\in\ZZ$ with $n=r^2F$. We write $(a;b)$ for the greatest common divisor of $a$ and $b$. Products as in the formula for $c_y$ in \Cref{thm:main} are meant to run over primes $p$.

We write coordinates of points in affine space as $(x_1,\dots,x_n)$, in (weighted) projective spaces as $[x_0:\dots:x_n]$, and in Cox coordinates as $(x_1:\dots:x_n)$.

If $U\subset \Spec R$ is an open subscheme and $I\subset R$ is an ideal, by $V_{U}(I)$ (respectively $D_{U}(I)$) we mean the closed subscheme $V(I)\cap U$ (respectively the open subscheme $D(I)\cap U$) defined by $I$ in $U$.

\subsection*{Acknowledgements}

DC and UD were supported by the Deutsche Forschungsgemeinschaft (DFG, 
German Research Foundation) -- RTG2965 -- Project number 512730679. DH was supported by the Institute for Basic Science (IBS-R032-D1).

\section{The surface}\label{sec:geometry}

\subsection{Singularities}\label{sec:singularities}

We first recall the relevant notions in surface singularities. A surface singularity $(X,p)$ is called a \emph{cyclic quotient singularity} of type $\frac{1}{n}(1,a)$ if it is analytically isomorphic to the germ of $\mathbb{C}^2/\mu_n$ at the image of the origin, where $\mu_n$ acts on $\mathbb{C}^2$ by
\[
(x,y)\mapsto(\zeta x,\zeta^a y),
\]
with $\zeta$ a primitive $n$-th root of unity, $1\leq a<n$, and $\gcd(n,a)=1$. The cyclic quotient singularity of type $\frac{1}{n+1}(1,n)$ is called a singular point of type $A_n$, and that of type $\frac{1}{4n}(1,2n-1)$ is called a singular point of type $K_n$, which is of Cartier index two. The index $1$ cover of a $K_n$-singularity is an $A_{2n-1}$-singularity.

We identify the singularities on our surface:

\begin{lemma}\label{lem:singularities}
  The surface $S$ in $\PP_\QQ(3,2,1,1)$ defined by \eqref{eq:equation_of_surface} has a $K_5$-singularity in $[0:1:0:0]$ and an $A_4$-singularity in $[0:0:0:1]$.
\end{lemma}

\begin{proof}
    We first perform the change of coordinates $x_0+\frac{1}{2}x_1x_3=x_0'$, so that the defining equation is in the form of \cite[Theorem~3.5]{KK09} and the surface is given by
    \[
    T=\{x_0'^2+x_2^5x_3-\tfrac{1}{4}x_1^2x_3^2=0\}\subset \PP_\QQ(3,2,1,1).
    \]
    This transformation preserves $[0:1:0:0]$ and $[0:0:0:1]$. We first check that $T$ has an $A_4$-singularity in $[0:0:0:1]$: the open subset $D_+(x_3)$ is 
    \[
    \Spec \QQ\left[\frac{x_0'}{x_3^3},\frac{x_1}{x_3^2},\frac{x_2}{x_3}\right]\left/\left(\left(\frac{x_0'}{x_3^3}\right)^2+\left(\frac{x_2}{x_3}\right)^5-\frac{1}{4}\left(\frac{x_1}{x_3^2}\right)^2\right)\right.,
    \]
    which is isomorphic over $\Qbar$ via $x_0'/x_3^3\mapsto y_0$, $x_2/x_3\mapsto y_1$, $x_1/x_3^2\mapsto 2 i y_2$ to
    \[\Spec \QQ\left[y_0,y_1,y_2\right]/\left(y_0^2+y_1^5+y_2^2\right),\]
    which defines an $A_4$-singularity.
 
    Now we identify the $K_5$-singularity. On the chart $x_1 \ne 0$, by setting $x_1=1$, we get the involution
\[
(x'_0,x_2,x_3) \mapsto (-x'_0,-x_2,-x_3).
\]
Put $z=x_2, b=x_3/2-z^5, u=b+x'_0$, and $v=b-x'_0$. The equation of the covering surface becomes $uv=z^{10}$, with an $A_9$-singularity at the origin, and the involution acts by $(u,v,z) \mapsto (-u,-v,-z)$.

Write this surface as $\mathbb{A}^2/\mu_{10}$ via $u=s^{10}$, $v=t^{10}$, and $z=st$, where $\mu_{10}$ acts with weights $(1,-1)$. Let $\zeta$ be a primitive twentieth root of unity and set $g(s,t)=(\zeta s,\zeta^9t)$. Since $\zeta^{10} = -1$, the action of $g$ on the quotient is given by $(u,v,z) \mapsto (-u,-v,-z)$. Moreover, $g^2(s,t)=(\zeta^2s,\zeta^{-2}t)$ generates the given $\mu_{10}$-action. Thus $[0:1:0:0]$ is the cyclic quotient singularity $\frac{1}{20}(1,9)$, which is of type $K_5$. Since $\det(g)=-1$, we have $\langle g\rangle\cap\mathrm{SL}_2=\langle g^2\rangle$. Hence $\mathbb{A}^2/\langle g^2\rangle\to\mathbb{A}^2/\langle g\rangle$ is the index-one cover.
\end{proof}

\begin{figure}[ht]
    \begin{center}
    \begin{tikzpicture}[scale=1.5]
        \node[circle, draw] (E8) at (0,0) {$E_8$};
        \node[circle, draw] (E9) at (1,0) {$E_9$};
        \node[rectangle, draw] (E10) at (2,0) {$E_{10}$};
        \node[circle, draw] (E11) at (3,0) {$E_{11}$};
        \draw [black] (3,0) circle (8.5pt);
        \node[circle, draw] (E1) at (4,0) {$E_1$};

        \node (E13) at (1,1) {$E_{13}$};
        \node[rectangle, draw] (E4) at (3,1) {$E_4$};
        \node[circle, draw] (E2) at (4,1) {$E_2$};

        \node[circle, draw] (E7) at (0,2) {$E_7$};
        \node[circle, draw] (E6) at (1,2) {$E_6$};
        \node[rectangle, draw] (E5) at (2,2) {$E_{5}$};
        \node[circle, draw] (E12) at (3,2) {$E_{12}$};
        \draw[black] (3,2) circle (8.5pt);
        \node[circle, draw] (E3) at (4,2) {$E_3$};

        \draw (E1) to (E2);
        \draw (E2) to (E3);
        \draw (E2) to (E4);
        \draw (E3) to (E12);
        \draw (E12) to (E5);
        \draw (E5) to (E6);
        \draw (E6) to (E7);
        \draw (E7) to (E8);
        \draw (E7) to (E13);
        \draw (E8) to (E13);
        \draw (E8) to (E9);
        \draw (E9) to (E10);
        \draw (E10) to (E11);
        \draw (E11) to (E1);
        \draw (E13) to (E4);
        
    \end{tikzpicture}
    \end{center}
    \caption{Configuration of curves on $\tS$: the $(0)$-curve is unmarked, $(-1)$-curves are inscribed in a box, $(-2)$-curves are circled, $(-3)$-curves are double-circled.}
    \label{fig:dynkin}
\end{figure}
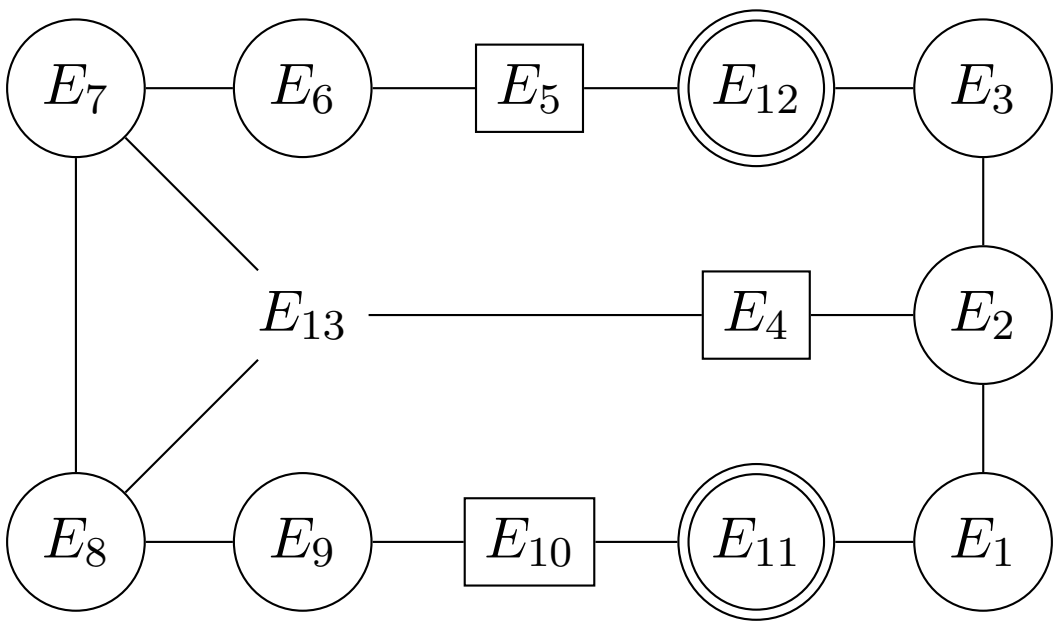

\subsection{Desingularization}

The identification of its singularities in \Cref{lem:singularities} shows that our surface $S$ has type $44$ in the classification of Alexeev--Nikulin \cite[Table~3]{AN06}, which lists the Dynkin diagram of negative curves of its \emph{right resolution} (see \cite[\S 0.3]{AN06}). By contracting the $(-1)$-curves in the right resolution of the $K_5$-singularity, we get the minimal resolution $\pi : \tS \to S$. Note that the resulting dual graph of the configuration agrees with \Cref{fig:dynkin} without the $(0)$-curve $E_{13}$.

Next, we construct $\tS$ as an iterated blow-up of $\rho: \tS \to \PP^2_\QQ$ in $\QQ$-rational points. We will see that, up to isomorphism, $\tS$ is the unique split surface over $\QQ$ with the given Dynkin diagram of negative curves (see \Cref{rem:unique}).

As in \cite[\S 2.1, Step~1]{Der14}, we observe that contracting first $E_4$ and then (the images of) $E_{10},E_5,E_9,E_6,E_{11},E_{12},E_1$, and finally $E_3$ results in the sequence of contractions of $(-1)$-curves
\begin{equation}\label{eq:sequence_of_blowups}
    \rho \colon \tS = \tS_9 \xrightarrow{\rho_9} \tS_8 \xrightarrow{\rho_8} \dots  \xrightarrow{\rho_2} \tS_1 \xrightarrow{\rho_1} \tS_0=\PP^2_\QQ.
\end{equation}
Using the same symbol for a curve on any one of the $\tS_i$ and for its strict transforms under blow-ups, we observe that (the images of) $E_2,E_7,E_8$ on $\PP^2_\QQ$ have self-intersection number $1$ and hence are lines. These three lines must be defined over $\QQ$ since $\tS$ is split. Furthermore, we observe that the lines $E_7,E_8$ in $\PP^2_\QQ$ must meet $E_2$ in two points distinct from the image of $E_4$ under $\rho_9$ on $E_2$. Indeed, $\rho_1,\rho_2,\rho_9$ blow up $E_7\cap E_2$, $E_8\cap E_2$, and another point on $E_2$, respectively. Up to a linear change of coordinates in $\PP^2_\QQ$, we may assume that these three points are $[0:0:1]$, $[0:1:0]$, $[0:1:-1]$, while $E_7$ meets $E_8$ in $[1:0:0]$. It will be useful to define $E_{13}$ as the line through $[1:0:0]$ and $[0:1:-1]$. On $\tS$, its strict transform (also denoted by $E_{13}$ by our convention) has self-intersection $0$ and fits into the Dynkin diagram as in \Cref{fig:dynkin}, with $E_7,E_8,E_{13}$ meeting in one point.

\begin{figure}[ht]
  \centering
\begin{align*}
 \begin{tikzpicture}[scale=0.7]
    \clip (-3.24, -3.24) -- (3.24, -3.24) -- (3.24, 3.24) -- (-3.24, 3.24) -- cycle;
    \foreach \x in {-3,...,3} \foreach \y in {-3,...,3} \fill (\x, \y) circle (1pt);
    \draw (1,0) circle (2pt);
    \draw (0,0) -- (4,0);
    \path (1, 0) node[anchor=south] {{\tiny{$E_7$}}};
    \draw (2,-1) circle (2pt);
    \draw (0,0) -- (8,-4);
    \path (2,-1) node[anchor=west] {{\tiny{$E_6$}}};
    \draw (3,-2) circle (2pt);
    \draw (0,0) -- (12,-8);
    \path (3,-2) node[anchor=north] {{\tiny{$E_5$}}};
    \draw (1,-1) circle (2pt);
    \draw (0,0) -- (4,-4);
    \path (1,-1) node[anchor=north] {{\tiny{$E_{12}$}}};
    \draw (0,-1) circle (2pt);
    \draw (0,0) -- (0,-4);
    \path (0,-1) node[anchor=east] {{\tiny{$E_3$}}};
    \draw (-1,-1) circle (2pt);
    \draw (0,0) -- (-4,-4);
    \path (-1,-1) node[anchor=east] {{\tiny{$E_2$}}};
    \draw (-1,0) circle (2pt);
    \draw (0,0) -- (-4,0);
    \path (-1,0) node[anchor=north] {{\tiny{$E_1$}}};
    \draw (-1,1) circle (2pt);
    \draw (0,0) -- (-4,4);
    \path (-1,1) node[anchor=north] {{\tiny{$E_{11}$}}};
    \draw (-2,3) circle (2pt);
    \draw (0,0) -- (-8,12);
    \path (-2,3) node[anchor=north] {{\tiny{$E_{10}$}}};
    \draw (-1,2) circle (2pt);
    \draw (0,0) -- (-4,8);
    \path (-1,2) node[anchor=west] {{\tiny{$E_9$}}};
    \draw (0,1) circle (2pt);
    \draw (0,0) -- (0,4);
    \path (0,1) node[anchor=west] {{\tiny{$E_8$}}};
  \end{tikzpicture}
\end{align*}
\caption{The complete fan $\Sigma$ of the toric surface $\tS'=\tS_8$ whose blow-up is $\tS$.}
  \label{fig:toricfan}
\end{figure}
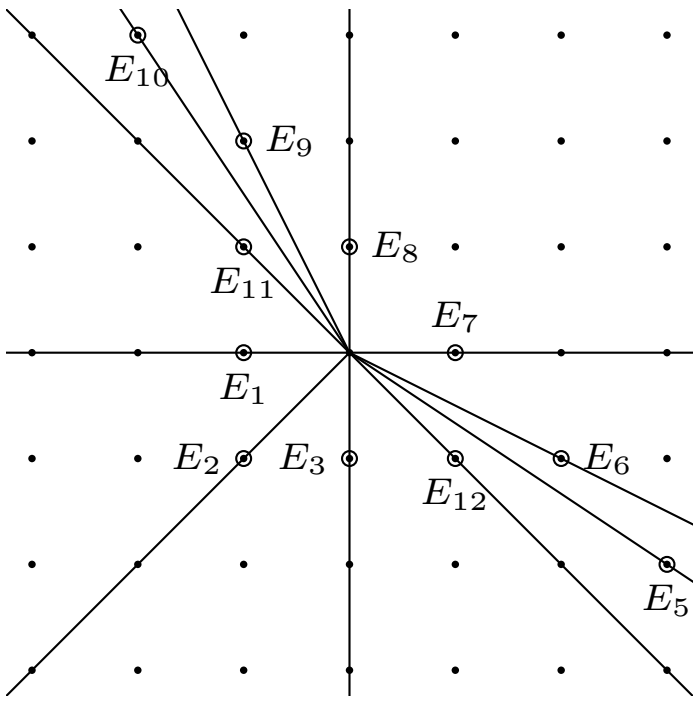

Conversely, we can describe $\rho_1,\dots,\rho_9$ as follows: We blow up $E_2\cap E_7$, giving the exceptional divisor $E_3$ on the blow-up; then $E_2 \cap E_8$ with exceptional divisor $E_1$; then $E_3 \cap E_7$ giving $E_{12}$; then $E_1\cap E_8$ giving $E_{11}$; then $E_7 \cap E_{12}$ giving $E_6$; then $E_8 \cap E_{11}$ giving $E_9$. After these six blow-ups, we have the toric weak del Pezzo surface $\tS_6$ of degree $3$ and type $3A_2$. Then we blow up $E_6 \cap E_{12}$ giving $E_5$; then $E_9 \cap E_{11}$ giving $E_{10}$.  These eight blow-ups give the smooth projective toric surface $\tS'=\tS_8$ whose fan in \Cref{fig:toricfan} has eleven rays (corresponding to the torus-invariant curves $E_{11},E_1,E_2,E_3,E_{12},E_5,\dots,E_{10}$ of self-intersection numbers $-3,-2,-1,-2,-3,-1,-2,-2,-2,-2,-1$, respectively) and eleven two-dimensional cones generated by all pairs of adjacent rays. Furthermore, it contains $E_{13}$, which has self-intersection number $1$, is not torus invariant, and meets $E_7,E_8$ (in the preimage of $[1:0:0]$) and $E_2$ (in the preimage of $[0:1:-1]$), but no other torus-invariant curves. Finally, the ninth blow-up $\rho_9$ in $E_2\cap E_{13}$ with exceptional divisor $E_4$ gives $\tS=\tS_9$.

\begin{remark}\label{rem:unique}
    We observe that any split surface with the same Dynkin diagram of all negative curves is isomorphic over $\QQ$ to $\tS$. Indeed, any such surface can be obtained from $\PP^2_\QQ$ by a sequence of blow-ups with the same combinatorial description, and the precise location of the blown-up points is uniquely determined by the lines $E_2,E_7,E_8$ in $\PP^2_\QQ$ and by the center of $\rho_9$ on $E_2$ away from its intersection points with $E_7,E_8$. Up to a linear change of coordinates, these may be assumed to be $\{y_i=0\}$ for $i \in \{0,1,2\}$ and the point $[0:1:-1]$ as above (which will lead to monic monomials in the relation \eqref{eq:Cox_relation} in the Cox ring below).
\end{remark}

\begin{remark}\label{rem:compactification}
    We observe that the methods from \cite{DL10,DL15} carry over to (minimal desingularizations of) del Pezzo surfaces of index $2$. In particular, the analogs of \cite[Lemma~5]{DL10} and \cite[Proposition~2.7, Lemma~4.1]{DL15} (together with the fact that $\tS$ has $12$ negative curves and a Picard group of rank $10$) show that neither $S$ nor $\tS$ are equivariant compactifications of $\Ga^2$ or any semidirect product $\Ga \rtimes \Gm$. Furthermore, they are not toric due to the last blowup $\rho_9$ in \eqref{eq:sequence_of_blowups} (essentially since the Dynkin diagram of negative curves on $\tS$ is not (part of) a ``circle''; see \cite[Remark~5]{Der14}).
\end{remark}

\subsection{Picard group}

We discuss different bases of $\Pic(\tS)$ and compute the anticanonical class and the classes of our curves $E_1,\dots,E_{13}$.

Let $\ell_0$ be the class of the total transform of a line on
$\PP^2_\QQ$. For $i \in \{1,\dots,9\}$, let $\ell_i$ be the class of the total
transform of the exceptional divisor of the $i$-th blow-up. Then
$\ell_0,\dots,\ell_9$ form a basis of $\Pic \tS$, with intersection form
$\ell_0^2=1$, $\ell_1^2=\dots=\ell_9^2=-1$ and $\ell_i\cdot \ell_j=0$
for $i \ne j$.

Going through the above blow-up construction of $\tS$, we compute the divisor classes
\begin{equation}\label{eq:degrees_Ei}
  \begin{aligned}
  \bE_1&=\ell_2-\ell_4,\quad \bE_2=\ell_0-\ell_1-\ell_2-\ell_9,\quad
  \bE_3=\ell_1-\ell_3,\quad \bE_4=\ell_9,\quad \bE_5=\ell_7,\\
  \bE_6&=\ell_5-\ell_7,\ \bE_7=\ell_0-\ell_1-\ell_3-\ell_5,\quad \bE_8=\ell_0-\ell_2-\ell_4-\ell_6,\quad \bE_9=\ell_6-\ell_8,\\
  \bE_{10}&=\ell_8,\quad \bE_{11}=\ell_4-\ell_6-\ell_8,\quad
  \bE_{12}=\ell_3-\ell_5-\ell_7,\quad \bE_{13}=\ell_0-\ell_9,\\
  -K_\tS&=3\ell_0-\ell_1-\dots-\ell_9.
  \end{aligned}
\end{equation}
Since in a blow-up the total transform of an effective divisor can be written as a sum of the strict transform and a multiple of the exceptional divisor, and $E_2,E_7,E_8,E_{13}$ are strict transforms of hyperplane sections of $\PP^2_\QQ$, the $\bE_i$ are a set of generators of $\Pic \tS$. By tracing the total transforms back through the sequence of blow-ups, we write the $\ell_i$ in terms of the $\bE_j$ as
\begin{align*}
\ell_0&=\bE_7+\bE_3+2\bE_{12}+3\bE_6+5\bE_5=\bE_8+\bE_1+2\bE_{11}+3\bE_9+5\bE_{10}\\
&=\bE_2+\bE_1+\bE_3+\bE_{11}+\bE_{12}+\bE_6+\bE_9+2\bE_5+2\bE_{10}+\bE_4=\bE_{13}+\bE_4,\\
\ell_1&=\bE_3+\bE_{12}+\bE_6+2\bE_5,\quad \ell_2=\bE_1+\bE_{11}+\bE_9+2\bE_{10},\quad \ell_3=\bE_{12}+\bE_6+2\bE_5,\\
\ell_4&=\bE_{11}+\bE_9+2\bE_{10},\quad \ell_5=\bE_6+\bE_5,\quad \ell_6=\bE_9+\bE_{10},\quad \ell_7=\bE_5,\quad \ell_8=\bE_{10},\quad \ell_9=\bE_4.
\end{align*}

\begin{remark}\label{rmk:Ebasis}
    Going through these representations of $\ell_0,\dots,\ell_9$ backwards, we observe that $\bE_1,\bE_3,\bE_4,\bE_5,\bE_6,\bE_9,\bE_{10},\bE_{11},\bE_{12}$ and any one of $\bE_2,\bE_7,\bE_8,\bE_{13}$ form a basis of $\Pic \tS$. Another basis is
    \[
    \bE_2,\bE_3,\bE_4,\bE_5+\ldots+\bE_{10},\bE_6,\ldots,\bE_{10},\bE_{12}.
    \]
    Indeed, it is enough to check that these ten elements generate $\Pic \tS\cong \ZZ^{10}$. The class $\bE_1$ is reached via the relation $\bE_1+2\bE_2+\bE_3+2\bE_4=\bE_5+\ldots+\bE_{10}$, and the class $\bE_{11}$ is reached by comparing the pullbacks of the lines $\{y_0=0\}$ and $\{y_1=0\}$ on $\PP^2$:
    \[
    E_1+E_2+E_3+E_4+2E_5+E_6+E_9+2E_{10}+E_{11}+E_{12}\sim E_3+3E_{6}+5E_5+E_7+2E_{12}.
    \]
\end{remark}

We can also express the anticanonical class of $\tS$ in terms of the exceptional curves:
\begin{align*}
-K_{\tS}&=2\bE_1+3\bE_2+2\bE_3+2\bE_4+\bE_{11}+\bE_{12}.
\end{align*}
By \cite[Section~1.2]{AN06},
\begin{equation}\label{eq:discrepancy}
    K_{\tS}=\pi^*(K_S)-1/2\sum_{E\in\F} \bE,
\end{equation}
where $\F=\{E_1,E_2,E_3,E_{11},E_{12}\}$ is the set of integral curves that are contracted to the singular point of index 2, our $K_5$-singularity $[0:1:0:0]$. Therefore,
\begin{align*}
    \pi^*(-K_S) &=\tfrac 1 2
                (5\ell_0-2\ell_1-2\ell_2-2\ell_3-2\ell_4-\ell_5-\ell_6-\ell_7-\ell_8-\ell_9).
\end{align*}
Furthermore, $\pi$ contracts the $(-2)$-curves $E_6,\dots,E_9$ to the $A_4$-singularity $[0:0:0:1]$.

\subsection{Cox ring and Cox coordinates}

Here, we compute the Cox ring of $\tS$ and determine the morphism $\tS \to S$ in Cox coordinates.

\begin{proposition}\label{prop:Cox_ring}
  A Cox ring of $\tS_{\Qbar}$ is
  \begin{equation*}
    \Cox(\tS_{\Qbar})=\Qbar[t_1,\dots,t_{13}]/(g),
  \end{equation*}
  with the relation $g$ as in \eqref{eq:Cox_relation}.
\end{proposition}

\begin{proof}
    Recall the toric variety $\tS'=\tS_8$, whose fan is in \Cref{fig:toricfan}, and the final blow-up $\rho_9 : \tS \to \tS'$ from \eqref{eq:sequence_of_blowups}. A Cox ring of $\tS'_{\Qbar}$ is given by the polynomial ring
    \begin{equation*}
        \Cox(\tS'_{\Qbar})=\Qbar[s_1,s_2,s_3,s_5,\dots,s_{12}],
    \end{equation*}
    where $s_i$ corresponds to the torus-invariant divisor $\rho_9(E_i)$ on $\tS'$.
    
    Using the algorithms and methods described in \cite{Der14,DHHKL15,HKL16}, we compute a Cox ring of our ninth blow-up from $\Cox(\tS'_{\Qbar})$. We obtain the generators $t_1,\dots,t_{13}$ corresponding to our curves $E_1,\dots,E_{13}$ on $\tS$ such that the pullback map is given by
    \begin{equation*}
        \rho_9^*: \Cox (\tS'_{\Qbar}) \rightarrow \Cox (\tS_{\Qbar}),\quad s_2 \mapsto t_2t_4,\ s_i \mapsto t_i \text{ for } i\neq 2,
    \end{equation*}
    and the relation above, which is a transformation of the relation $y_1+y_2+(-y_1-y_2)=0$ between the equations defining our four lines in $\PP^2_\QQ$:
    \begin{equation*}
        \rho(E_2)=\{y_0=0\},\quad \rho(E_7)=\{y_1=0\},\quad \rho(E_8)=\{y_2=0\}, \quad \rho(E_{13})=\{-y_1-y_2=0\};
    \end{equation*}
    see \cite[\S 2.3]{Der14}.
\end{proof}

Therefore, a universal torsor over $\tS_{\Qbar}$ is given by
\begin{equation}\label{eq:universal_torsor_Qbar}
\Ybar = \Spec  \Cox(\tS_{\Qbar}) \setminus Z,
\end{equation}
where the irrelevant ideal \cite[Corollary~1.6.3.6]{ADHL} defines
\begin{equation}\label{eq:irrelevantideal}
Z=V(A_{1,2},A_{2,3},A_{3,12},A_{12,5},A_{5,6},A_{6,7},A_{7,8,13},A_{8,9},A_{9,10},A_{10,11},A_{11,1},A_{2,4},A_{4,13}),
\end{equation}
with
\begin{equation*}
    A_{i_1,\dots,i_j}=\prod_{k \in \{1,\dots,13\}\setminus\{i_1,\dots,i_j\}}t_k.
\end{equation*}
Similarly, by \cite[Proposition~2.1.3.4]{ADHL} and with the notation $A'_{i,j} = \prod_{k \in \{1,2,3,5,\dots,12\} \setminus \{i,j\}} s_k$, a universal torsor over $\tS'_{\Qbar}$ is $\Ybar' = \Spec \Cox(\tS'_{\Qbar})\setminus Z'$, where
\begin{equation}\label{eq:toric_irrelevant_ideal}
    Z'=V(\{A'_{i,j} : i,j \in \{1,2,3,5,\dots,12\} \text{ with } E_i \cap E_j \ne \emptyset\}),
\end{equation}
since the blow-up $\rho_9$ does not change the configuration of $E_1,E_2,E_3,E_5,\dots,E_{12}$.

Now we describe a desingularization $\tS \rightarrow S$ explicitly. We already know that such a morphism exists, that it contracts exactly the $(-2)$- and $(-3)$-curves and what the pullback of $K_S$ along any such morphism must be. Here, we are merely choosing coordinates that match the ones of $S\hookrightarrow\PP_\QQ(3,2,1,1)$ in order to determine the pullback to $\tS$ of the naive height on $S$.

\begin{proposition}\label{prop:tS_to_weighted_projective_space}
    The morphism $\tS \to \PP_\QQ(3,2,1,1)$ sending $E_1\cup E_2\cup E_3 \cup E_{11}\cup E_{12}$ to $[0:1:0:0]$ and any point $(t_1:\dots:t_{13})$ in its complement to 
    \begin{equation}\label{eq:anticanonical_monomials}
        [t_1^3t_2^4t_3^4t_4t_5^5t_6^4t_7^3t_8^2t_9t_{11}^2t_{12}^4
        :t_1t_2t_3t_6t_7^2t_8^2t_9t_{11}t_{12}t_{13}
        :t_1t_2t_3t_5t_6t_7t_8t_9t_{10}t_{11}t_{12}
        :t_1^2t_2^3t_3^2t_4^2t_{11}t_{12}]
    \end{equation}
    has image $S \subset \PP_\QQ(3,2,1,1)$ defined by \eqref{eq:equation_of_surface}. The monomials in its definition have degrees $-3K_\tS, -2K_\tS, -K_\tS, -K_\tS$, respectively.
\end{proposition}

\begin{proof}
The $\QQ$-Cartier pullbacks of $x_0, x_2, x_3$ have nonintegral coefficients along the exceptional locus over the $K_5$-point. Therefore, it might not be possible to use the embedding $S\hookrightarrow \PP_\QQ(3,2,1,1)$ directly to describe $\tS\rightarrow S$. However, we can bypass this issue by using the weighted-Veronese embedding  $\PP_\QQ(3,2,1,1)\hookrightarrow\PP_{\QQ}^{22}$ given by the line bundle $\OO_{\PP_\QQ(3,2,1,1)}(6)$.

We label the variables of $\PP_\QQ^{22}=\Proj\QQ[y_i]_{i \in I}$ with the set 
\begin{equation}\label{eq:weight6}
I=\{i = (i_0,i_1,i_2,i_3):3i_0+2i_1+i_2+i_3=6\}
\end{equation}
corresponding to the weighted monomials of degree 6. We define $y_i$ as
\begin{equation}\label{eq:coxdesing}
    \left(t_1^{\frac{3}{2}}t_2^{\frac{5}{2}}t_3^{\frac{5}{2}}t_4t_5^{5}t_6^{4}t_7^{3}t_8^{2}t_9t_{11}^\frac{1}{2}t_{12}^\frac{5}{2}\right)^{i_0}\cdot
    \left(t_6t_7^2t_8^2t_9t_{13}\right)^{i_1}\cdot
    \left(t_1^\frac{1}{2}t_2^\frac{1}{2}t_3^\frac{1}{2}t_5t_6t_7t_8t_9t_{10}t_{11}^\frac{1}{2}t_{12}^\frac{1}{2}\right)^{i_2}\cdot
    \left(t_1^{\frac{3}{2}}t_2^{\frac{5}{2}}t_3^{\frac{3}{2}}t_4^{2}t_{11}^{\frac{1}{2}}t_{12}^{\frac{1}{2}}\right)^{i_3};
\end{equation}
here, the fractional exponents above are purely formal and the weight-6-condition \eqref{eq:weight6} guarantees that every $y_i$ has integral exponents. Then a desingularization $\tS\rightarrow S$ is given by
\[
(t_1:\ldots:t_{13})\mapsto [y_i]_{i \in I}.
\]
This can be verified by checking that the Cox monomials above generate the corresponding linear system and satisfy the relations of the Veronese embedding $\PP_\QQ(3,2,1,1)\hookrightarrow \PP^{22}_\QQ$ and the relation $y_{(2,0,0,0)}+y_{(1,1,0,1)}+y_{(0,0,5,1)}=0$ corresponding to \eqref{eq:equation_of_surface}. 

However, we prefer to check this in a way that also explains how one can come up with the morphism above in the first place. We begin by noticing that each $L_i$ as in \eqref{eq:lines} is equivalent, as a $\QQ$-Cartier divisor, to $-\frac 1 2 K_S$. As we will see in \Cref{lem:points_on_lines}, $L_i$ is isomorphic to $\PP^1$. Therefore, its strict transform $C$ in $\tS$ must also be smooth and rational (i.e., $C \cong \PP^1$). By the projection formula, by \eqref{eq:discrepancy} and since $S$ has degree $K_S \cdot K_S=1$, we have
\[
C\cdot K_{\tS}+\frac{1}{2}C\cdot \sum_{E\in\mathcal F} E= C\cdot\pi^*K_S=\pi_* C\cdot K_S=-\frac{1}{2}.
\]
The second summand in the left hand side must be $1/2$ because $C\rightarrow L_i$ is an isomorphism and so $C$ only has one point
mapping to the $K_5$-point of $S$, and $C$ must intersect $\bigcup_{E\in \mathcal{F}}E$ in a reduced point because $C\rightarrow L_i$ gives an isomorphism of schemes between $C\cap \bigcup_{E\in \mathcal{F}}E$ and $[0:1:0:0]$. Therefore, we have $C\cdot(-K_{\tS})=1$, hence $C^2=-1$ by adjunction. Since there are exactly three $(-1)$-curves on $\tS$, they must precisely be the strict transforms of $L_1,L_2,L_3$ (and any other negative curve on $\tS$ has self-intersection $\le -2$ and so must be contracted under any desingularization $\tS\rightarrow S$).
Next, we note that $L_1$ does not contain the $A_4$-singularity $[0:0:0:1]$, while $L_2$ and $L_3$ do. Therefore, $E_4$ must be mapped to $L_1$, while $E_5$ is mapped to $L_2$ or $L_3$, and $E_{10}$ to the other one.
There is an automorphism of $S$, namely 
\[
  x_0+\tfrac{1}{2} x_1x_3\mapsto -(x_0+\tfrac{1}{2} x_1x_3),
\] 
exchanging $L_2$ with $L_3$ and fixing $L_1$, so we may assume that $E_5$ is mapped to $L_2$, and $E_{10}$ is mapped to $L_3$. The Weil divisors given on $S$ by $x_0,x_2,x_3$ are
\[
  D_0=5L_2+L_1,\quad D_2=L_2+L_3,\quad D_3=2L_1,
\]
respectively. We can compute their pullback (as $\QQ$-Cartier divisors) to $\tS$ by imposing that if $E_i'$ appears in $D_j$, then $E_i$ appears in $\pi^* D_j$ with the same multiplicity and that for any exceptional curve $E_k$ being contracted we have $E_k\cdot D_j=0$. The solutions are precisely the bases of the exponents $i_0, i_2, i_3$ in \eqref{eq:coxdesing}, and the basis of $i_1$ is then determined using the defining equation of $S$ and the Cox relation.

Note that the fact that in the basis of $i_0,i_2,i_3$ we have fractional exponents proves that the pullbacks to $\tS$ of the vanishing loci of $x_0,x_2,x_3$ in $S$ are not Cartier divisors. Since the canonical class is Cartier on $S\setminus\{[0:1:0:0]\}$, the pullbacks of the coordinates $x_0,x_1,x_2,x_3$ of $S$ can be expressed in Cox coordinates on $\tS\setminus(E_1\cup E_2\cup E_3\cup E_{11}\cup E_{12})$. To do so, it is enough to find a monomial $\mu$ in 
$t_1^{1/2},t_2^{1/2},t_3^{1/2},t_{11}^{1/2},t_{12}^{1/2}$ such that
\[
\mu^3 y_{(1,0,0,0)},\ \mu^2 y_{(0,1,0,0)},\ \mu y_{(0,0,1,0)},\ \mu y_{(0,0,0,1)}
\]
have integer exponents. For example, $\mu=(t_1t_2t_3t_{11}t_{12})^{1/2}$ works and leads to the map in our statement.
\end{proof}

\section{Universal torsor parameterization}\label{sec:UT}

In this section, we parameterize the rational points on $\tS$ by integral points on a $\ZZ$-model of our universal torsor \eqref{eq:universal_torsor_Qbar}; see \Cref{prop:param}.

\subsection{An integral model of the universal torsor}

For our universal torsor \eqref{eq:universal_torsor_Qbar} over $\Qbar$, we construct a $\ZZ$-model
\begin{equation*}
  \Y \to \tSS,
\end{equation*}
which is a universal torsor under $\GmZ^{10}$. Here, $\tSS$ is the blow-up of $\PP^2_\ZZ$ in the sequence of nine blow-ups analogous to \eqref{eq:sequence_of_blowups}. We apply and extend the strategy from \cite[Proposition~4.1]{FP16}. While going through this technical subsection, it might be helpful to have the following informal geometric picture in mind: we are looking for an integral model whose geometry is the same modulo every prime.

We construct integral models as in \cite[Construction~3.1]{FP16}. We choose generators $t_i,s_i$ of the Cox rings of $\tS_{\Qbar}$ and $\tS'_{\Qbar}$ as in \Cref{prop:Cox_ring} and generators $A_I,A'_I$ of their irrelevant ideals as in \eqref{eq:irrelevantideal} and \eqref{eq:toric_irrelevant_ideal}, respectively. With $g$ as in \eqref{eq:Cox_relation}, we define
\begin{equation*}
    R= \ZZ [t_1,\ldots,t_{13}]/(g), \qquad R'= \ZZ[s_1,s_2,s_3,s_5,\ldots,s_{12}].
\end{equation*}
Let
\begin{equation}\label{eq:integralmodel}
    \tau\colon\Y\rightarrow\tSS,\qquad \tau'\colon\Y'\rightarrow\tSS'
\end{equation}
be the models of $\Ybar\rightarrow \tS_{\Qbar}$,  $\Ybar'\to \tS'_{\Qbar}$ obtained from
\begin{equation*}
    (R,A_{1,2},\ldots,A_{7,8,13},\ldots, A_{11,1},A_{2,4},A_{4,13}), \qquad 
    (R',A'_{1,2},\ldots,A'_{7,8},\ldots, A'_{11,1}),
\end{equation*}
respectively, via \cite[Construction~3.1]{FP16}. Let $b \coloneq \rho_9 : \tS \to \tS'$ be the final blow-up from \eqref{eq:sequence_of_blowups}.

In the following result, $\Top$ is the forgetful functor from schemes to topological spaces.

\begin{lemma}\label{rmk:invclosed}
    Let $X$ be a Noetherian scheme and let $\pi:Y\rightarrow X$ be an fpqc-torsor under a smooth $X$-group scheme $G$ of finite type. If $D\subset Y$ is $G$-invariant reduced closed subscheme, then the set-theoretic image $\Top(\pi)(\Top(D))$ of $D$ is closed and $D=\pi^{-1}(\pi(D))$, where $\pi(D)$ is the scheme-theoretic image. In particular, $D\rightarrow \pi(D)$ is a pullback of $\pi$ and therefore a $G_{\pi(D)}$-torsor.
\end{lemma}

\begin{proof}
    Since $\pi$ is flat it is open. In addition, since $D$ is $G$-invariant, 
    $\Top(\pi)(\Top(Y)\setminus \Top(D))$ and $\Top(\pi)(\Top(D))$ are disjoint, and by surjectivity of $\pi$ we have that $\Top(\pi)(\Top(D))=\Top(X)\setminus \Top(\pi)(\Top(Y)\setminus \Top(D))$ is closed. Since $D$ is reduced, since $\Top(\pi)(\Top(D))$ is closed, and since $\pi$ is quasi-compact we have that $\pi(D)$ is $\Top(\pi)(\Top(D))$ equipped with reduced structure. Note that, since $D$ is $G$-invariant, we have 
    \[
    \Top(D)=\Top(\pi)^{-1}(\Top(\pi)(\Top(D)))=\Top(\pi)^{-1}(\Top(\pi(D)))=\Top(\pi^{-1}(\pi(D))).
    \]
    Note that $Y\rightarrow X$ is smooth because $G$ is smooth and smoothness is fpqc-local on the base \cite[Tag~02VL]{SP}. Since torsors are stable under base-change, $\pi^{-1}(\pi(D))\rightarrow \pi(D)$ is a $G_{\pi(D)}$-torsor. Since reducedness is a local property for the smooth site \cite[Tag~034E]{SP}, $\pi^{-1}(\pi(D))$ is reduced and so it coincides with $D$ because they have the same support and are reduced.
\end{proof}

In the situation of and with the notation from \cite[Construction~3.1]{FP16}, we say that the closed subscheme of $X$ defined by a homogeneous ideal $I \subset R$ is the scheme-theoretic image along $\pi$ of the closed subscheme of $Y$ defined by $I$.

\begin{lemma}\label{lem:flatcenter}
    The homogeneous ideal $J=(s_2,s_1s_8s_9^3s_{10}^5s_{11}^2+s_3s_5^5s_6^3s_7s_{12}^2)$ is prime in $R'$. The closed subscheme $C$ of $\tSS'$ defined by $J$ is smooth over $\Spec\ZZ$.
\end{lemma}

\begin{proof}
We consider the projection $R'\rightarrow \ZZ[s_1,s_3,s_5,\ldots,s_{12}]$ modding out $(s_2)$. Note that $J$ contains the kernel of this projection. The image of $J$ is $(s_1s_8s_9^3s_{10}^5s_{11}^2+s_3s_5^5s_6^3s_7s_{12}^2)$, which is prime because its generator is primitive and of degree one in $s_7$, hence irreducible. Hence $J$ is prime.

By \cite[Remark~3.2]{FP16} and \cite[Remarks~8.6]{Sal98}, $\Y'\rightarrow \tSS'$ is a universal torsor. We aim to give a good description of the map $V_{\Y'}(J)\rightarrow C$ and to deduce the flatness of $C$ from it. In all the open subsets $D_{\Spec R'}(A'_{i,j})\subset \Y'$ with $i,j\neq 2$, our ideal $J$ defines the empty subscheme. We therefore have $V_{\Y'}(J)\subset D_{\Spec R'}(A'_{1,2})\cup D_{\Spec R'}(A'_{2,3})$. We look at $D_{\Spec R'}(A'_{1,2})$. Here $s_8,s_9,s_{10},s_{11}$ are invertible, so another set of generators for the extension of $J$ to the localization $R'_{A'_{1,2}}$ is $(s_2, s_1+s_3s_5^5s_6^3s_7s_{12}^2(s_8s_9^3s_{10}^5s_{11}^2)^{-1})$, so the quotient is isomorphic to $\ZZ[s_3,s_5,\ldots,s_{12}]_{s_3 s_5\cdots s_{12}}$, and the class of $s_1$ in it is invertible. This proves $V_{\Y'}(J)\cap D_{R'}(A'_{1,2})\subset D_{R'}(A'_{2,3})$, and an analogous proof shows the inclusion with $1$ and $3$ exchanged. Therefore, $V_{\Y'}(J)\subset D_{R'}(A'_{1,2})$ and, the isomorphism of rings
\begin{equation*}
\Xi^\#: R'_{A'_{1,2}}/(J) \rightarrow \ZZ[s_3,s_5\ldots,s_{12}]_{s_3 s_5\cdots s_{12}},
\quad s_1 \mapsto -s_3s_5^5s_6^3s_7s_{12}^2(s_8s_9^3s_{10}^5s_{11}^2)^{-1},\ s_2 \mapsto 0
\end{equation*}
induces an isomorphism of schemes
\[
  \Xi: V_{\Y'}(J)\rightarrow \GG_{m,\ZZ}^9.
\]
Since $b(E_3),b(E_5),\ldots,b(E_{12})$ is a basis of the acting torus $\Pic(\tS'_{\Qbar})$, the action induced by the acting torus of $\Y'\rightarrow \tSS'$ on $V_{\Y'}(J)$ is compatible with the one induced by $\Xi^{-1}$, so $V_{\Y'}(J)$ is a copy of the acting group equivariantly embedded in the torsor $\Y'$. Because of \Cref{rmk:invclosed} and the fact that torsors represent the set-theoretic quotient of the functor of points, the image of $V_{\Y'}(J)$ under $\Y'\rightarrow \tSS'$ must be $\Spec\ZZ$. 
\end{proof}

\begin{lemma}\label{lem:blowupinregralmodel}
    The $\ZZ$-model $\tSS$ as in \eqref{eq:integralmodel} is a blow-up of $\tSS'$ along $C$ as in \Cref{lem:flatcenter}.
\end{lemma}

\begin{proof}
    It is enough to check that the pair 
    \[
        ((R,A_{1,2},\ldots,A_{7,8,13},\ldots, A_{11,1},A_{2,4},A_{4,13}),(R',A'_{1,2},\ldots,A'_{7,8},\ldots, A'_{11,1}))
    \]
    satisfies the assumptions of \cite[Proposition~3.9]{FP16}.
    
    As in \cite[Proposition~3.8]{FP16}, $C_A$ is the ideal of $\ZZ[t_1,\ldots,t_{13}]$ defined by the Cox relation $g$ and the generators $A_{1,2},\ldots,A_{7,8,13},\ldots, A_{11,1},A_{2,4},A_{4,13}$ of the irrelevant ideal and $C_A'$ is the ideal of $\ZZ[t_1,\ldots,t_{13}]$ generated by
\begin{equation*}
    g, t_2b^*A'_{1,2},\ldots,t_2b^*A'_{7,8},\ldots, t_2b^*A'_{11,1},t_{13}b^*A'_{1,2},\ldots,t_{13}b^*A'_{7,8},\ldots, t_{13}b^*A'_{11,1}. 
\end{equation*}

We now check that $\sqrt{C_A}=\sqrt{C_A'}$. We begin with $\sqrt{C_A}\subset\sqrt{C_A'}$. If $I=\{i,j\}$ with $i,j\neq 4$ (note: $I=\{7,8,13\}$ is the only set of indices of $A$
where $13$ appears, so we also have $i,j\neq 13$) we have $A_{i,j}\in\sqrt{(t_{13}b^*(A'_{i,j}))}$. In addition, $A_{7,8,13}\in\sqrt{(t_{2}b^*(A'_{7,8}))}$, $A_{2,4}\in\sqrt{(t_{13}b^*(A'_{2,3}))}$, and $A_{4,13}\in\sqrt{(t_{2}b^*(A'_{2,3}))}$,
so all generators of $C_A$ lie in $\sqrt{C'_A}$ and so $\sqrt{C_A}\subset \sqrt{C'_A}$.

We next check the converse inclusion. Let
\begin{equation*}
    M_1=t_1t_8t_9^3t_{10}^5t_{11}^2,\quad M_2=t_3t_5^5t_6^3t_7t_{12}^2,\quad M_3=t_4t_{13},  
\end{equation*}
be the terms of the relation \eqref{eq:Cox_relation}. We distinguish the following cases:
\begin{itemize}
\item $E_i, E_j$ lie in the bottom row of \Cref{fig:dynkin}. Since $i,j\neq 2$, we have
$s_2\mid A'_{i,j}$ and so $t_2t_4\mid b^* A'_{i,j}$. We have to check that $t_{13}b^* A'_{i,j}, t_2b^* A'_{i,j}$ lie in $\sqrt{C_A}$.
The first belonging holds because
\[
t_{13}b^* A'_{i,j}=t_{13}t_4\prod_{k\neq i,j,4,13} t_k=\prod_{k\neq i,j} t_k=A_{i,j}.
\]
To check the second belonging we have to exploit the Cox relation. We have
\[
t_{2}b^* A'_{i,j}=t_2t_4\prod_{k\neq i,j,4,13} t_k=t_2^2\prod_{k\neq i,j,2,13} t_k,
\]
so it is enough to check that
\[
T_{i,j}^n\coloneq \left(\prod_{k\neq i,j,13} t_k\right)^n\in \sqrt{C_A}
\]
for some positive $n$. For convenience, we choose $n$ larger than any exponent appearing in the Cox relation, so $n>5$. We can write
\[
T_{i,j}^n=M_2\prod_{k\neq i,j,13}t_k^{e_k}\in (M_2 T_{i,j}),
\]
since we chose $n$ larger than the larger exponent appearing in $M_2$ and so all the $e_k$ are $\ge 1$. Since $M_1+M_2+M_3\in C_A$, it is enough to check that $M_1T_{i,j}$ and $M_3T_{i,j}$ lie in $\sqrt{C_A}$. For $M_1T_{i,j}$, note that both $t_i$ and $t_j$ appear in $M_1$, and so the only variable not appearing in $M_1T_{i,j}$ is $t_{13}$, and so $M_1T_{i,j}\in (A_{7,8,13})$. As for $M_3T_{i,j}$, we have that all the variables of $T_{i,j}$ and $t_{13}$ lie there, and so $M_{3}T_{i,j}\in (A_{i,j})$.

\item $E_i, E_j$ lie in the top row of \Cref{fig:dynkin}. The argument above applies verbatim exchanging $M_1$ and $M_2$.

\item $(i,j)=(7,8)$. We have $A'_{7,8}=s_1 s_2s_3 s_5s_6s_9s_{10}s_{11}s_{12}$
\[
t_2b^*(s_1 s_2s_3 s_5s_6s_9s_{10}s_{11}s_{12})=t_1 t_2^2t_3t_4 t_5t_6t_9t_{10}t_{11}t_{12}\in (A_{7,8,13}),
\]
\[
t_{13}b^*(s_1 s_2s_3 s_5s_6s_9s_{10}s_{11}s_{12})=t_1 t_2t_3t_4 t_5t_6t_9t_{10}t_{11}t_{12}t_{13}\in (A_{7,8,13}).
\]

\item $(i,j)=(1,2)$. We have $A'_{1,2}=s_3 s_5s_6\cdots s_{12}$. We have
\[
T_2\coloneq t_2b^*(A'_{1,2})=\prod_{k\neq 1,4,13} t_k,
\]
note that all the variables of $M_2$ appear and so with the same argument as in the first bullet point (with $T_2$ instead of $T_{i,j}$) in order to check $T_2\in \sqrt{C_A}$ it's enough to check that $M_1T_2, M_3T_2$ lie in $\sqrt{C_A}$. This holds because $M_1T_2\in (A_{4,13})$ and $M_3 T_2\in (A_{1,2})$. We are left with checking that
\[
T_{13}\coloneq t_{13}b^*(A'_{1,2})=\prod_{k\neq 1,2,4} t_k
\]
lies in $\sqrt{C_A}$. Again, all the variables of $M_2$ appear in $T_{13}$ and so it's enough to check that $M_1T_{13}$ and $M_3 T_{13}$ lie in $\sqrt{C_A}$. This happens because $M_1T_{13}\in(A_{2,4})$ and $M_3T_{13}\in (A_{1,2})$.
\item $(i,j)=(2,3)$. This is symmetric to the case $(1,2)$.
\end{itemize}

Next, we show that $(R',A'_{1,2},\ldots,A'_{7,8},\ldots,A'_{11,1})$ and $(R,A_{1,2},\ldots,A_{7,8,13},\ldots A_{11,1},A_{2,4},A_{4,13})$ satisfy the assumption \cite[(3.3)]{FP16}. The first statement follows from \cite[Remark~3.4]{FP16} since the $A'_I$ define complements of toric subvarieties of $\tS'_{\Qbar}$ given by cones in the fan $\Sigma$ of $\tS'$ (\Cref{fig:toricfan}) and an affine toric variety has trivial Picard group. As for $R$, the open subset of $\tS_{\Qbar}$ associated with $A_{i,j}$ for $i,j\neq 4$ is isomorphic to an open subset of the open subset of $\tS'_{\Qbar}$ associated with $A'_{i,j}$ (because they are away from the exceptional divisor in the blow-up $b$), and similarly for $A_{7,8,13}$ and $A'_{7,8}$. The latter define affine toric varieties, with trivial Picard groups.

We are left the open subsets $U_{2,4}$ and $U_{4,13}$ of $\tS_{\Qbar}$ associated with with $A_{2,4}$ and $A_{4,13}$, respectively. We pick the following basis of $\Pic(\tS_{\Qbar})$: $H,E_1,E_3,\ldots,E_6,E_9,\ldots,E_{12}$, where $H$ is the pullback of a hyperplane section of $\PP^2_\QQ$ along the sequence of nine blow-ups defined before. Note that an effective representative of $H$ in $\Pic(\tS_{\Qbar})$ is supported in $E_8,E_9,E_{10},E_{11},E_1$, so $H$ is trivial in $U_{2,4}$ and $U_{4,13}$, because they are away from $E_1,E_3,E_5,\ldots,E_{12}$. By the same argument, $E_1,E_3,\ldots,E_6,E_9,\ldots,E_{12}$ are also linearly equivalent to 0 on $U_{2,4}$ and $U_{4,13}$. Since $E_{4}\sim H-E_{13}$, $E_4$ is trivial on $U_{2,4}$. Since $E_2+E_4\sim H-E_1-E_3-2E_5-E_6-E_9-2E_{10}-E_{11}-E_{12}$, $E_2$ is also trivial in $\Pic(U_{2,4})$. Therefore, all elements of a set of generators of $\Pic(\tS_{\Qbar})$ restrict to 0 in $\Pic U_{2,4}$, implying that the latter is trivial. The case of $U_{4,13}$ is proved with the same argument but exchanging the roles of $H\sim E_4 + E_{13}$ and $H\sim E_1+E_2+E_3+E_4+2E_5+E_6+E_9+2E_{10}+E_{11}+E_{12}$.

\medskip

The second to last assumption to check is that the ideal $I'$ defined by $g,t_4-1$ in $\R\coloneq \ZZ[t_1,\ldots,t_{13}]$ satisfies $I'_{\Qbar} \cap \R=I'$, where if $B$ is a $\ZZ$-algebra by $I'_{B}$ we mean the extension of $I'$ to $\R\otimes_{\ZZ} B$. We do it in two steps: $I'_{\QQ}\cap \R=I'$ and $I'_{\Qbar}\cap \R_{\QQ}=I'_{\QQ}$.

For the first step, we prove preliminarily that $I'$ is prime. Indeed evaluating $t_4$ at 1 gives a surjective ring homomorphism $\R\rightarrow \ZZ[t_1,t_2,t_3,t_5,\ldots t_{13}]$ whose kernel is contained in $I'$ and where the image of $I'$ is generated by $t_1t_8t_9^3t_{10}^5t_{11}^2+t_3t_5^5t_6^3t_7t_{12}^2+t_{13}$, which is irreducible (and so generates a prime ideal because the ambient ring is an UFD) because it has degree 1 in $t_{13}$ and is primitive. Therefore, $I'$ is prime by correspondence of prime ideals in quotients. Now, $\R_{\QQ}$ is the localization of $\R$ at $\ZZ\setminus \{0\}$. Since  $I'\cap(\ZZ \setminus \{0\})=\emptyset$, by the correspondence of prime ideals in localizations, we have that $I'_{\QQ}\cap \R=I'$.

For the second step, we note that $I'_{\Qbar}$ is prime by the same irreducibility argument after modding out $t_4-1$. The inclusion $I'_{\QQ}\subset I'_{\Qbar}\cap\R_{\QQ}$ is automatic, so we are left with checking $\supseteq$. Denote $\tilde{I}'=I'_{\Qbar}\cap\R_{\QQ}$, and note that it is a prime ideal because it is the contraction of a prime ideal. Suppose by contradiction that $I'_{\QQ}\subsetneq \tilde{I}'$. By the Hauptidealsatz, $(0)\subsetneq (t_{4}-1)\subsetneq I'_{\Qbar}$ is a maximal chain of prime ideals in $\R_{\Qbar}$, and since $\R_{\Qbar}$ is catenary we have that the height of $I'_{\Qbar}$ is 2. On the other hand, we have the chain $(0)\subsetneq (t_{4}-1)\subsetneq I'_{\QQ}\subsetneq \tilde{I}'$ of four prime ideals and the extension $\QQ\subset\Qbar$ is integral (and so $\R_{\QQ}\subset\R_{\Qbar}$ is too). The fact that the last chain has length 4 contradicts the going-up theorem, which only allows lengths up to 3.

The last assumption we have to check is that the ideal defining the closure of the pullback of the center of the blow-up $\tS\rightarrow \tS'$ inside $\Spec\Cox(\tS')$ is prime. The argument for the primality of $J$ in $R'$ given in \Cref{lem:flatcenter} adapts verbatim if we replace the coefficient ring $\ZZ$ with $\Qbar$.
\end{proof}

\begin{remark}\label{rem:dimension}
    Let $S$ be an irreducible scheme that is flat over a base $B$, and $C$ an irreducible closed subscheme of $S$ that is flat over $B$. If $\Top(C)\subsetneq \Top(S)$, then the relative dimension of $C$ over $B$ is strictly smaller than the one of $S$ over $B$.

    Indeed, since the image of $S$ is irreducible, we may assume that $B$ is irreducible. Let $\eta$ be the generic point of $S$, and $\xi$ the generic point of $B$. Since flatness implies torsion-freeness, $\eta$ maps to $\xi$. Since $\eta\notin C$, we have $\Top(C_\xi)\subsetneq\Top(S_\xi)$. Since $\eta$ is dense in $S$, it must also be dense in $S_{\xi}$, and so $S_{\xi}$ is irreducible and so $\dim C_\xi<\dim S_{\xi}$.
\end{remark}

\begin{lemma}\label{lem:blowupbasechange}
    Let $K$ be a number field, let $S$ be a smooth, irreducible, noetherian $\OO_K$-scheme, and let $C\subsetneq S$ be a closed irreducible subscheme that is smooth over $\OO_K$. Blowing $C$ up commutes with base-change, i.e., for all $\p\in\Spec\OO_K$, we have
    \[
    (\Bl_C S)_\p=\Bl_{C_\p}(S_\p),
    \]
    where the subscript $\p$ denotes the base-change to $k(\p)$.
    In addition, $\Bl_C S$ and the inverse image of $C$ in it are smooth over $\OO_K$, and $\Bl_C S$ is irreducible.
\end{lemma}

\begin{proof}
    First, we prove that $\Bl_C S$ is flat over $\OO_K$. Since the blow-up is a local construction and flatness is a local property, we can assume that $S$ is affine. We denote $A=\OO_S(S)$ and we denote by $I$ the ideal of $A$ defining $C$. We have $\Bl_C S=\Proj B$, with 
    \[
    B\coloneq A\oplus I\oplus I^2\oplus\ldots
    \]
    Recall that for modules over a Dedekind domain flatness is equivalent to torsion-freeness, and so a submodule of a flat module is flat. In particular, $A$ and all the $I^n$ are free from $\OO_K$-torsion and so $B$ is flat over $\OO_K$. Consider a homogeneous element $f$ of positive degree in $B$: localization is exact, so $B_f$ is flat over $\OO_K$ and its degree-0-part $[B_f]_0$ is also flat over $\OO_K$ (again because for modules over Dedekind domains flatness is equivalent to torsion-freeness). This proves that the open subscheme $D_+(f)$ of $\Proj B$ is flat over $\OO_K$, and since this holds for arbitrary $f$ we have that $\Proj B$ is flat over $\OO_K$.
    
    Since $C\rightarrow S$ is a regular embedding, the inverse image
    \[
    E_C S\coloneq\Proj \bigoplus_{n\ge 0}I^n/I^{n+1}
    \]
    of $C$ in $\Bl_C S$ is a projective bundle (and therefore flat) over $C$, which is flat over $\OO_K$. Therefore, $E_C S$ is also flat over $\OO_K$.
    By the blow-up closure lemma, $\Bl_{C_\p}(S_\p)$ is the scheme-theoretic closure of $(S_\p\setminus C_\p)\times_S \Bl_CS$ in $(\Bl_C S)_\p$. 
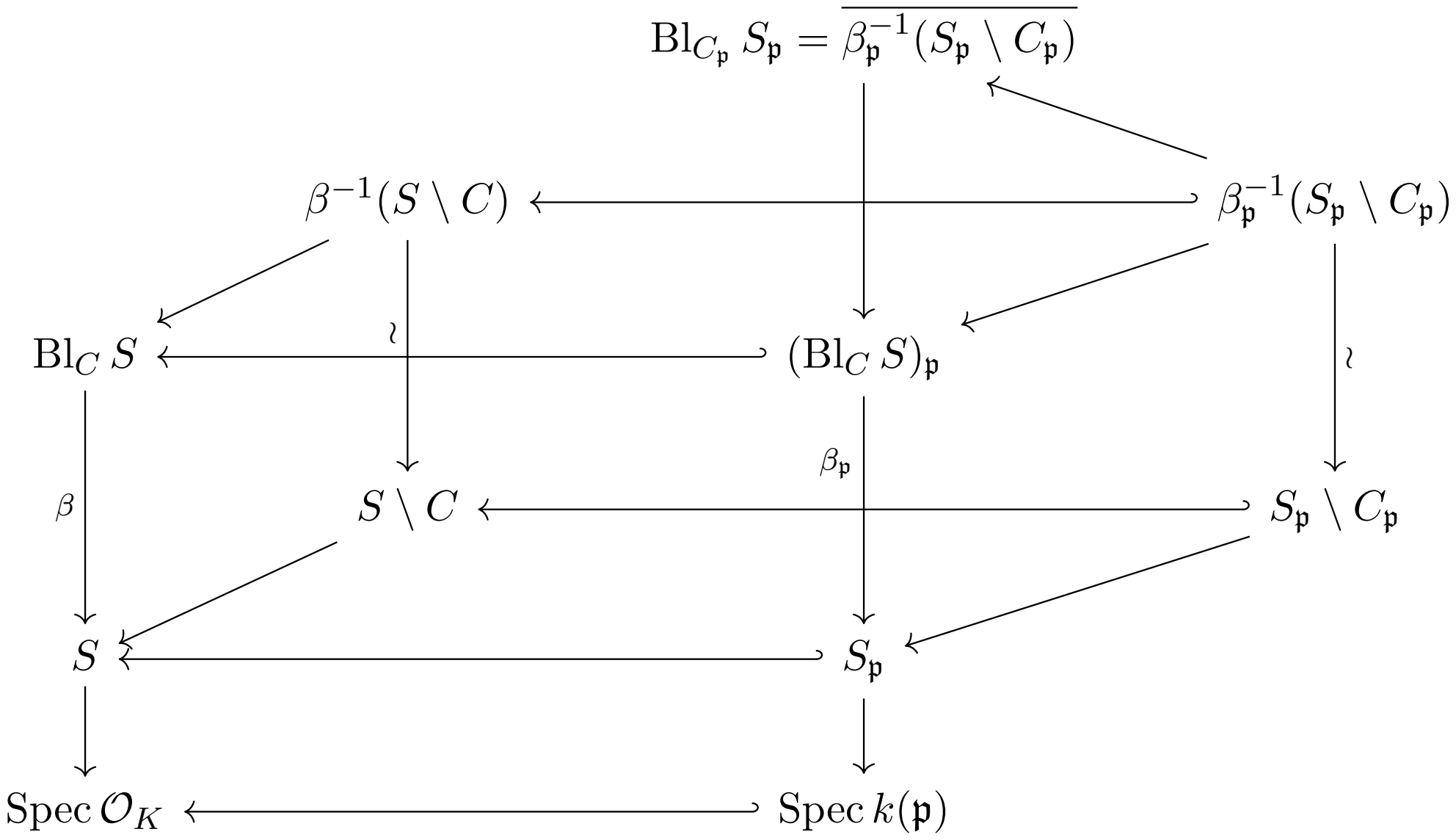
\[\begin{tikzcd}
	&& {\Bl_{C_\p}S_\p=\overline{\beta_\p^{-1}(S_\p\setminus C_\p)}} & \\
	& {\beta^{-1}(S\setminus C)} && {\beta_\p^{-1}(S_\p\setminus C_\p)} \\
	{\Bl_C S} && {(\Bl_C S)_\p} \\
	& {S\setminus C} && {S_\p\setminus C_\p} \\
	S && {S_\p} \\
	{\Spec\OO_K} && {\Spec k(\p)}
	\arrow[from=1-3, to=3-3]
	\arrow[from=2-2, to=3-1]
	\arrow["\begin{array}{c} \wr\\{} \end{array}\hspace{-5pt}"', from=2-2, to=4-2]
	\arrow[from=2-4, to=1-3]
	\arrow[hook', from=2-4, to=2-2]
	\arrow[from=2-4, to=3-3]
	\arrow["\wr", from=2-4, to=4-4]
	\arrow["\beta"', from=3-1, to=5-1]
	\arrow[hook', from=3-3, to=3-1]
	\arrow["\begin{array}{c}\beta_\p\\{}\\{}\end{array}\hspace{-5pt}"', from=3-3, to=5-3]
	\arrow[from=4-2, to=5-1]
	\arrow[hook', from=4-4, to=4-2]
	\arrow[from=4-4, to=5-3]
	\arrow[from=5-1, to=6-1]
	\arrow[hook', from=5-3, to=5-1]
	\arrow[from=5-3, to=6-3]
	\arrow[hook', from=6-3, to=6-1]
\end{tikzcd}\]

    Note that (the converse of) miracle flatness applies both to $S$ and $\Bl_C S$. Indeed, $S$ is regular by \cite[Theorem 23.7]{Mat87}, and (since $C$ is regularly embedded in $S$ and so by \cite[Theorem II.8.21A(e)]{Har77} the exceptional divisor is regular, then for all $P\in E_CS$ we have $\dim_P \Bl_C S\le  \dim T_P \Bl_C S \le \dim T_P E_CS+1=\dim_P E_CS+1=\dim_P \Bl_C S$ and so $\Bl_CS$ is also regular along $E_C S$) $\Bl_C S$ also is, both are irreducible (since blow-up preserves irreducibility), and their structural morphism to $\Spec \OO_K$ is flat.
    Therefore, $S_\p$ is of pure dimension $\dim S_K$ and that $C_\p$ has pure dimension $\dim C_K<\dim S_K$ (\Cref{rem:dimension}), so $S_\p\setminus C_\p$ is a dense open in $S_\p$. On the other hand $\Bl_C S$ also has equidimensional and pure-dimensional fibers, and the pullback of $S_\p \setminus C_\p$ to $(\Bl_C S)_\p$ is the complement of the pullback of $E_C S$, and the latter has smaller dimension. Therefore, $S_\p\setminus C_\p$ is dense in $(\Bl_C S)_\p$ and so the scheme-theoretic closure of $S_\p\setminus C_\p$ in $(\Bl_C S)_\p$ has the same topological space as $(\Bl_C S)_\p$.
    
    We are left with checking that the scheme structures coincide. Indeed, $\Bl_C S$ is regular, hence the effective Cartier divisor $(\Bl_C S)_\p$ is Cohen-Macaulay and so has the $S_1$ property. On the other hand, we have a closed embedding $\Bl_{C_\p} S_\p\rightarrow (\Bl_C S)_\p$ that is a homeomorphism and away from $(E_C S)_\p$ (which, again by dimension, is not dense in any irreducible component of $(\Bl_C S)_\p$) is an isomorphism of schemes. Therefore, the open subset of $(\Bl_C S)_\p$ isomorphic to $S_\p\setminus C_\p$ (which is a smooth $k(\p)$-scheme of finite type) contains all the points of codimension 0 of $\Bl_{C_\p}S_\p$, hence $(\Bl_C S)_\p$ also has the property $R_0$. This implies that $(\Bl_C S)_\p$ is reduced, hence the surjective closed embedding $\Bl_{C_\p} S_\p\rightarrow (\Bl_C S)_\p$ must be an isomorphism.

    We now know that the fiber of $\Bl_C S$ over $k(\p)$ is the blow-up of a smooth $k(\p)$-scheme of finite type along a smooth subscheme, and must hence be smooth. Therefore, $\Bl_C S$ is smooth over $\Spec\OO_K$ because it is flat and has smooth fibers. Analogously, $E_C S$ is flat over
    $\OO_K$ and its fiber over $k(\p)$ is a $\PP^{\codim_{S_\p}C_\p-1}$-bundle over $C_\p$, which is therefore smooth.
\end{proof}

\begin{proposition}\label{prop:universal_torsor}
    The map $\Y\rightarrow \tSS$ as in \eqref{eq:integralmodel} is a universal torsor.
\end{proposition}

\begin{proof}
    To prove that $\Y\rightarrow \tSS$ is a universal torsor we proceed as in \cite[Proposition~4.1]{FP16}. The only thing that has to be checked from the proof of their part (i) to also work in our case is that $\tSS$ is a blow-up of $\tSS'$, which has been proved in \Cref{lem:blowupinregralmodel}. Since its fan in \Cref{fig:toricfan} is smooth, the toric surface $\tSS'$ is smooth over $\ZZ$; furthermore, by \Cref{lem:flatcenter}, the blow-up $\tSS$ is in a smooth $\ZZ$-subscheme of $\tSS'$, so
    \Cref{lem:blowupbasechange} applies and the proof of (ii) verbatim adapts. As for (iii), the only missing assumptions for \cite[Theorem~3.3]{FP16} are that $(R,A_{1,2},\ldots,A_{7,8,13},\ldots A_{11,1},A_{2,4},A_{4,13})$ satisfies the assumption \cite[(3.3)]{FP16}, which was checked in \Cref{lem:blowupinregralmodel}, and that $\tSS$ is smooth over $\Spec\ZZ$, which holds by \Cref{lem:blowupbasechange}.
\end{proof}

\subsection{Coprimality of global sections}

In order to translate our counting problem to $\Y$, we also have to pullback the height function to $\Y$, and in particular
deal with the coprimality conditions appearing together with the maximum. We provide here some tools showing that under suitable assumptions this is no issue at all.

\begin{lemma}\label{lem:bpfcoprime}
Let $R=\OO_K[t_1,\ldots,t_N]/(g_1,\ldots,g_s),f_1,\ldots,f_r$ and $Y\rightarrow X$ be as in \cite[Construction~3.1]{FP16}, and denote by $(D_i)_{\Kbar}$ the divisor of $X_{\Kbar}$ corresponding to the Cox variable $t_i\in R_{\Kbar}=\Cox(X_{\Kbar})$. Assume that $X_{\Kbar}$ is smooth and that $f_1,\ldots,f_r$ are the elements $\prod_{i\in \{1,\ldots,N\}\setminus I}t_i$ for $I\subset\{1,\ldots,N\}$ such that $\bigcap_{i\in I}(D_{i})_{\Kbar}\neq\emptyset$. If $s_1,\ldots,s_n$ are monic monomials of $R$ of the same degree such that the linear system they define on $X_{\Kbar}$ is basepoint-free, then $V_Y(s_1,\ldots,s_n)=\emptyset$.
\end{lemma}

\begin{proof}
We prove the contraposition. Assume that $s_1(P)=\ldots=s_n(P)=0\in k(P)$ for some $P\in Y$. Hence, for every $i \in \{1,\dots,n\}$, there exists a $t_{j(i)}$ appearing in the monomial $s_i$ such that $t_{j(i)}(P)=0$, which implies $Y\not\subset D_{\Spec R}(t_{j(1)},\ldots,t_{j(n)})$. We claim that 
\begin{equation}
\label{eq:Dnonempty}
\bigcap_{i=1}^{n}(D_{j(i)})_\Kbar\neq\emptyset.
\end{equation}
Indeed, if this
were not the case, we would have that for each $l$ one of the $t_{j(i)}$ appears in the monomial 
$f_l$, and so $(f_1,\ldots,f_r)\subset(t_{j(1)},\ldots,t_{j(n)})$, which implies 
$Y=D_{\Spec R}(f_1,\ldots,f_r)\subset D_{\Spec R}(t_{j(1)},\ldots,t_{j(n)})$, contradiction. Since the support of the divisor associated with $s_i$ contains $D_{j(i)}$, every point in \eqref{eq:Dnonempty} is a basepoint of $s_1,\dots,s_n$ over $\Kbar$.
\end{proof}

\begin{corollary}
Under the assumptions of \Cref{lem:bpfcoprime}, we have $(s_1(y),\ldots,s_n(y))=(1)\subset\OO_K$ for all $y\in Y(\OO_K)$, viewing the global sections $s_i$ as maps $Y(\OO_K)\rightarrow \AAA^1(\OO_K)=\OO_K$.
\end{corollary}

\begin{proposition}\label{prop:coprimecoords}
Any set of sections of a line bundle $L$ on $\tS$ consisting of monic monomials of $R$ and generating a basepoint-free linear system gives regular functions on $\Y$ as in \eqref{eq:integralmodel} that are coprime at all of its $\ZZ$-points.
\end{proposition}

\begin{proof}
As in the proof of \Cref{prop:universal_torsor}, $\tSS$ is smooth over $\Spec\ZZ$. The set of generators \eqref{eq:irrelevantideal} of the irrelevant ideal is of the form required to apply \Cref{lem:bpfcoprime}.
\end{proof}

\begin{remark}\label{rem:coprimecoords}
The linear system 
\[
\{t_1^3t_2^5t_3^5t_4^2t_5^{10}t_6^8t_7^6t_8^4t_9^2t_{11}t_{12}^5,
      t_6^3t_7^6t_8^6t_9^3t_{13}^3,
      t_1^3t_2^3t_3^3t_5^6t_6^6t_7^6t_8^6t_9^6t_{10}^6t_{11}^3t_{12}^3,
      t_1^9t_2^{15}t_3^9t_4^{12}t_{11}^3t_{12}^3\}
\]
of degree $-6\pi^*(K_S)$, coming from the closed embedding $S\hookrightarrow \PP_\QQ(3,2,1,1)$ (see \eqref{eq:coxdesing}), and
\[
\{t_1t_2^2t_3t_4^2,t_5t_6t_7t_8t_9t_{10}\}
\]
coming from the Iitaka fibration $\tS\rightarrow\PP^1_\QQ$ (see \eqref{eq:Iitaka_in_Cox_coordinates} below) are of the shape prescribed in \Cref{prop:coprimecoords}, so they induce coprime regular functions on the $\ZZ$-points of 
$\Y$.
\end{remark}

\subsection{Parametrization and height}

We now have all the tools to translate the counting problem from rational points on $S$ to integral points on $\Y$.

\begin{proposition}\label{prop:param}
  We have
  \begin{equation*}
      N_{U,H}(B)=\frac{1}{2^{10}} \#\{(t_1,\dots,t_{13}) \in \ZZ_{\ne 0}^{12} \times \ZZ : \eqref{eq:Cox_relation},\ (t_i;t_j)=1\text{ if }E_i \cap E_j = \emptyset,\  H(t_1,\dots,t_{13}) \le B\}
  \end{equation*}
  where
  \begin{equation*}
    H(t_1,\dots,t_{13})\coloneq \max\left\{
    \begin{aligned}
      &|t_1^3t_2^5t_3^5t_4^2t_5^{10}t_6^8t_7^6t_8^4t_9^2t_{11}t_{12}^5|^{1/6},
      |t_6^3t_7^6t_8^6t_9^3t_{13}^3|^{1/6},\\
      &|t_1^3t_2^3t_3^3t_5^6t_6^6t_7^6t_8^6t_9^6t_{10}^6t_{11}^3t_{12}^3|^{1/6},
      |t_1^9t_2^{15}t_3^9t_4^{12}t_{11}^3t_{12}^3|^{1/6}
    \end{aligned}
    \right\}.
  \end{equation*}
\end{proposition}

\begin{proof}
  This is proved using the universal torsor $\Y \to \tSS$ over $\ZZ$ constructed in \Cref{prop:universal_torsor}, as in \cite[Lemma~4.3]{FP16}.

  For the height condition, we observe that the greatest common divisor of $x_0^2,x_1^3,x_2^6,x_3^6$ as in \eqref{eq:anticanonical_monomials} written in Cox coordinates of degree $-6K_\tS$ is precisely $t_1^3t_2^3t_3^3t_{11}^3t_{12}^3$. By \eqref{eq:discrepancy}, the monomials in $H$ have degree $6\pi^*(-K_S)$ and are always coprime when evaluated at the integral points of $\Y$ by  \Cref{rem:coprimecoords}.
\end{proof}

\begin{remark}
  Alternatively, \Cref{prop:param} can be proved as follows. This is based on the same geometric considerations, but can be checked in a completely elementary way.
  
  Let $W \subset \PP^3_\QQ$ with coordinates $[t_2:t_7:t_8:t_{13}]$ be the open subset of the hyperplane defined by $t_7+t_8+t_{13}=0$ where $t_2t_7t_8 \ne 0$. Note that $U$ as in \eqref{eq:U} is the subset of $S$ with $x_0x_2x_3(x_0+x_1x_3)\ne 0$. We have an isomorphism
  \begin{equation*}
      U \to W, \qquad [x_0:x_1:x_2:x_3] \mapsto [x_2^2x_3:x_0:-(x_0+x_1x_3):x_1x_3],
  \end{equation*}
  over $\QQ$, with inverse
  \begin{equation*}
      W \to U, \qquad [t_2:t_7:t_8:t_{13}] \mapsto [t_2^4t_7^3t_8^2: t_2t_7^2t_8^2t_{13}: t_2t_7t_8: t_2^3].
  \end{equation*}
  
  It induces a $(2:1)$-map $\Psi_0$ from
  \begin{equation*}
      W_0 \coloneq \{(t_2,t_7,t_8,t_{13})\in \ZZ^4 : (t_2;t_7;t_8;t_{13})=1,\ t_7+t_8+t_{13}=0,\ t_2t_7t_8 \ne 0\}
  \end{equation*} to $U(\QQ)$.
  We note that $W_0$ is essentially the same as
  \begin{equation*}
      \{(t_1,\dots,t_{13}) \in \ZZ_{\ne 0}^{12} \times \ZZ : (t_2;t_7;t_8;t_{13})=1,\  t_1=t_3=\dots=t_6=t_9=\dots=t_{12}=1,\ \eqref{eq:Cox_relation}\},
  \end{equation*}
  and the map $\Psi_0$ is then given by the four monomials in \eqref{eq:anticanonical_monomials}.
  
  For $r = 1,\dots,9$, we construct a $(2:1)$-map $\Phi_r : W_r \to W_{r-1}$ as follows. Let $(a,b,c)$ be the $r$-th triple among
  \begin{equation*}
      (3,2,7),(1,2,8),(12,3,7),(11,1,8),(6,7,12),(9,8,11),(5,6,12),(10,9,11),(4,2,13).
  \end{equation*}  
  Let $W_r$ be defined as $W_{r-1}$ with the condition $t_a=1$ removed and with the coprimality conditions replaced by $(t_j;t_k)=1$ for all $j \ne k$ with $E_j\cap E_k = \emptyset$ on $\tS_r$ as in \eqref{eq:sequence_of_blowups}. Given $(t_1,\dots,t_{13}) \in W_{r-1}$, define $g\coloneq \pm(t_b;t_c) \in \ZZ_{\ne 0}$ (uniquely up to sign) and replace $(t_a,t_b,t_c)$ (with $t_a=1$) by $(g,t_b/g,t_c/g)$. Then the new $(t_1,\dots,t_{13})$ is an element of $W_r$. Conversely, given $(t_1,\dots,t_{13}) \in W_r$, we construct its image under $\Phi_r$ by replacing $(t_a,t_b,t_c)$ with $(1,t_at_b,t_at_c)$, which results in an element of $W_{r-1}$. Furthermore, we check that the $(2^{r+1}:1)$-map $\Psi_r \coloneq \Psi_{r-1}\circ \Phi_r : W_r \to U(\QQ)$ is also given by \eqref{eq:anticanonical_monomials}.

  Finally, the coprimality conditions imply that the gcd in the denominator of $H(\Psi_9(t_1,\dots,t_{13}))$ (for $H$ as in \eqref{eq:height}) is $t_1^3t_2^3t_3^3t_{11}^3t_{12}^3$, which therefore agrees with $H(t_1,\dots,t_{13})$ as in the statement of our proposition. Hence $\Psi_9$ is a $(2^{10}:1)$-map from the set of the elements of $W_9$ satisfying $H(t_1,\dots,t_{13}) \le B$ to the set of rational points in $U$ of height at most $B$.
\end{remark}

We note that $t_1^{a_1}\cdots t_{13}^{a_{13}}$ is a monomial (possibly with fractional exponents) of degree $\pi^*(-K_S)$ if and only if $a_1,\dots,a_{13}$ are nonnegative rational numbers satisfying $\sum_{i=1}^{13} a_i\bE_i = \pi^*(-K_S)$. The set of all such $(a_1,\dots,a_{13})$ is a polytope in $\QQ^{13}$ defined by ten equalities and thirteen inequalities (cf.\ \cite[\S 3.5]{BBDG1}). The following monomials defining $\hcal$ correspond to the vertices of this polytope and will be crucial for estimating error terms in the next section.

 Let
 \begin{align*}
 \hcal_1(t_1,\ldots,t_{13}) & = |t_6^5t_7^{10}t_8^{10}t_9^5t_{13}^5|^{1/10},\\
 \hcal_2(t_1,\ldots,t_{13}) & = |t_1^{15}t_2^{25}t_3^{15}t_4^{20}t_{11}^5t_{12}^5|^{1/10},\\
 \hcal_3(t_1,\ldots,t_{13}) & = |t_1^3t_2^5t_3^7t_5^{20}t_6^{16}t_7^{12}t_8^{8}t_9^{4}t_{11}t_{12}^9|^{1/10},\\
 \hcal_4(t_1,\ldots,t_{13}) & = |t_1^7t_2^5t_3^3t_6^4t_7^8t_8^{12}t_9^{16}t_{10}^{20}t_{11}^9t_{12}|^{1/10}.
 \end{align*}
 For $\{i_1,\dots,i_r\} \subset \{1,2,3,4\}$, we define
 \begin{equation}\label{eq:extremal_heights}
     \hcal_{i_1,\dots,i_r}(t_1,\ldots,t_{13})\coloneq \max_{j\in \{i_1,\dots,i_r\}}\{\hcal_j(t_1,\ldots,t_{13})\}.
 \end{equation}
 In particular, let $\hcal(t_1,\ldots,t_{13})=\hcal_{1,2,3,4}(t_1,\ldots,t_{13})$.

\begin{proposition}\label{prop:height}
    For all $t_1,\dots,t_{13} \in \RR$ satisfying \eqref{eq:Cox_relation}, $H(t_1,\dots,t_{13}) \asymp \hcal(t_1,\dots,t_{13})$ 
\end{proposition}

\begin{proof}
  Let $H_i$ be the $i$-th monomial appearing in the definition of $H$. We define $\sigma\in S_{13}$ as the permutation of the indices $1,\ldots,13$ that corresponds to flipping horizontally the diagram in \Cref{fig:dynkin}. We define 
    \begin{equation*}
        \sigma(H_i)(t_1,\ldots,t_{13})\coloneq  H_i(t_{\sigma(1)},\ldots,t_{\sigma(13)}),\quad
        \sigma(H)(t_1,\ldots,t_{13})\coloneq \max_{i=1,\ldots,4}|\sigma(H_i)(t_1,\ldots,t_{13})|^{1/6}.
    \end{equation*}
    Geometrically, exchanging $E_i$ with $\sigma(E_i)$ corresponds to applying the projectivity fixing the image of $E_2$ and exchanging the image of $E_7$ and $E_8$ in $\PP^2_\QQ$. 
    
    As a preliminary step, we prove the following: if $t_1,\ldots,t_{13}$ satisfy \eqref{eq:Cox_relation}, then $H(t_1,\ldots,t_{13})\le B$ implies $\sigma(H)(t_1,\ldots,t_{13})\ll B$. Indeed, let
    \[M_1=t_1t_8t_9^{3}t_{10}^5t_{11}^2,\quad M_2=t_3t_5^5t_6^3t_{7}t_{12}^2,\quad M_3=t_4t_{13}.
    \]
    be the three terms of the Cox relation \eqref{eq:Cox_relation}. We observe that $\sigma$ exchanges $M_1$ with $M_2$ and preserves $M_3$, so it also preserves \eqref{eq:Cox_relation}. We also note that $H_2,H_3$ and $H_4$ are preserved by $\sigma$. Hence it remains to prove that $|H(t_1,\ldots,t_{13})|^6\le B^6$ implies $|\sigma(H_1)(t_1,\ldots,t_{13})|^6\ll B^6$. The idea is now to write $H_1$ as the product of a power of $M_2$ and a $\sigma$-invariant monomial $M_4$, and then exploit the Cox relation to bound $M_1M_4$. To this purpose, we have
    \[
    H_1(\underline{t})=M_2^2 M_4,\quad \sigma(H_1)(\underline{t})=M_1^2M_4,
    \]
    where
    \[
    M_4\coloneq \underline{t}^{(3,5,3,2,0,2,4,4,2,0,1,1,0)}.
    \]
    The Cox relation now gives $M_1^2=(M_2+M_3)^2$, so (by the inequality $M_2^2+M_3^2\ge 2|M_2M_3|$) it suffices to prove that $H(\underline{t})\le B$ implies $|M_2^2 M_4|\ll B^6$ and $|M_3^2M_4|\ll B^6$. Indeed, we have
    \[
    |M_2^2M_4|=|H_1(\underline{t})|,\quad |M_3^2M_4|=|H_2(\underline{t})|^{2/3}|H_4(\underline{t})|^{1/3}.
    \]
    This concludes the preliminary step. 
  
  We now prove the proposition. We have $\hcal_1=|H_2|^{1/6}$ and $\hcal_2=|H_4|^{1/6}$. Furthermore,
  \[
  \hcal_3(\underline{t})^{10}=|M_5M_2^2|,
  \]
  where 
  \[
  M_5\coloneq \underline{t}^{(3,5,5,0,10,10,10,8,4,0,1,5,0)}
  \]
  As before, in order to prove that $H(\underline{t})\le B$ implies $\hcal_3(\underline{t})\ll B$, it is enough to prove that $H(\underline{t})\le B$ implies $|M_5 M_1^2|\ll B^{10}$ and $|M_5 M_3^2|\ll B^{10}$. Indeed,
  \[
  |M_5 M_1^2|=|H_3|^{10/6}\le B^{10},\quad |M_5 M_3^2|= |H_1|\cdot |H_2|^{2/3}\le B^{10}.\]
  Using the preliminary step and $\hcal_4=\sigma(\hcal_3)$, we also deduce $\hcal_4(\underline{t}) \ll B$.
  
  Conversely, $|H_1|=\hcal_2\hcal_3^5$, $|H_2|^{1/6}=\hcal_1$, $|H_3|^{1/3}=\hcal_3\hcal_4$, and $|H_4|^{1/6}=\hcal_2$.
\end{proof}

\section{The expected formula}\label{sec:expected}

Since $\pi: \tS \to S$ is not a crepant resolution \eqref{eq:discrepancy}, we are in the setting of the version of Manin's conjecture from \cite{BM90,BT98}.

By \cite[Conjecture~C']{BM90}, we expect
\begin{equation}\label{eq:expected_asymptotic}
  N_{U,H}(B) \sim c B^\afr(\log B)^{\bfr-1},
\end{equation}
where 
\begin{equation*}
  \afr=\inf\{t \in \RR : t\cdot \pi^*(-K_S)+K_\tS \in \Eff(\tS)\}
\end{equation*}
and $\bfr$ is the codimension of the minimal face of $\Eff(\tS)$
containing $\afr\cdot \pi^*(-K_S)+K_\tS$.

In our case, one can check that $\afr=2$ and $\bfr=1$ using the fact that the effective cone $\Eff(\tS)$ is generated by the degrees of the generators of $\Cox(\tS)$, which are listed in \eqref{eq:degrees_Ei}. We compute
\begin{equation*}
    L \coloneq \afr\cdot \pi^*(-K_S)+K_\tS = \bE_1+2\bE_2+\bE_3+2\bE_4.
\end{equation*}

\subsection{Iitaka fibration}

As in \cite[Remark~2.4.4]{BT98}, we consider the Iitaka fibration
\begin{equation}\label{eq:Iitaka_fibration}
    \phi : \tS \to \Proj\left(\bigoplus_{n \ge 0}H^0(\tS,\OO_\tS(n L))\right).
\end{equation}
By Kawamata vanishing, $\dim H^0(\tS,\OO_\tS(nL)) = \chi(nL)$, which is $n+1$ by Riemann--Roch. Hence the direct sum in \eqref{eq:Iitaka_fibration} is $\QQ[s_0,s_1]$ with $s_0=t_1t_2^2t_3t_4^2$, $s_1=t_5\cdots t_{10}$. Therefore, we obtain
\begin{equation}\label{eq:Iitaka_in_Cox_coordinates}
    \phi : \tS \to \PP^1_\QQ,\quad   (t_1:\dots:t_{13}) \mapsto [t_1t_2^2t_3t_4^2:t_5t_6t_7t_8t_9t_{10}]
\end{equation}
in Cox coordinates.

From \eqref{eq:projection_to_P1}, recall the rational map $\phi':S \dashrightarrow\PP^1_\QQ$. We observe that $\phi$ (uniquely) extends $\phi'\circ\pi$ because $\phi(p) = \phi'(\pi(p))$ holds for all $p \in \tS \setminus (E_1\cup E_2\cup E_3\cup E_{11}\cup E_{12})$. Indeed, by \eqref{eq:anticanonical_monomials},
\begin{equation*}
[x_3:x_2]=[t_1^2t_2^3t_3^2t_4^2t_{11}t_{12}:t_1t_2t_3t_5t_6t_7t_8t_9t_{10}t_{11}t_{12} ] = [t_1t_2^2t_3t_4^2:t_5t_6t_7t_8t_9t_{10}].
\end{equation*}

\begin{remark}
  Note that there are precisely two singular fibers for $\phi$, namely the fiber over $[0:1]$ with corresponding divisor $E_1+2E_2+E_3+2E_4$ and the fiber over $[1:0]$ with corresponding divisor $E_5+\dots+E_{10}$. The divisors $E_{11}$ and $E_{12}$ are sections of $\phi$, while $E_{13}$ is a double section.
\end{remark}

To avoid the singular fibers, we consider $V=\PP^1_\QQ \setminus \{[0:1],[1:0]\}$ in the base of \eqref{eq:Iitaka_in_Cox_coordinates}. In Cox coordinates, the smooth fibers can be described as follows: Given a rational point $y = [y_0:y_1] \in V(\QQ)$, we
have 
\begin{equation*}
    \phi^{-1}(y) = \{(y_0:1:1:1:y_1:1:\dots:1:t_{11}:t_{12}:t_{13}) \in \tS\}.
\end{equation*}
Indeed, by definition, every point in $\phi^{-1}(y)$ has the form
\begin{equation*}
    \left(\frac{y_0}{t_2^2t_3t_4^2}:t_2:t_3:t_4:\frac{y_1}{t_6\cdots t_{10}}:t_6:\dots:t_{13}\right) \in \tS
\end{equation*}
with $t_2t_3t_4t_6\cdots t_{10} \ne 0$. This can be rewritten as a point in the set above by acting with $(1,t_2^{-1},t_3^{-1},t_4^{-1},1,t_6^{-1},\dots,t_{10}^{-1}) \in \Gm^{10}(\QQ)$ interpreted as an element of the N\'eron--Severi torus via the basis
\begin{equation*}
    (e_1,\dots,e_{10})=(\bE_{12},\bE_2,\bE_3,\bE_4,\bE_5+\dots+\bE_{10},\bE_6,\dots,\bE_{10})
\end{equation*}
of $\Pic(\tS)$, with $\bE_1=-2e_2-e_3-2e_4+e_5$ and $\bE_5=e_5-e_6-\dots-e_{10}$ (see \Cref{rmk:Ebasis}). We observe that
\begin{equation*}
  \phi^{-1}(y) \to \PP^1_\QQ,\quad (y_0:1:1:1:y_1:1:\dots:1:t_{11}:t_{12}:t_{13})\mapsto [t_{11}:t_{12}]
\end{equation*}
is an isomorphism, with inverse map
\begin{equation}\label{eq:fiber}
    [z_0:z_1] \mapsto(y_0:1:1:1:y_1:1:\dots:1:z_0:z_1:-y_0z_0^2-y_1^5z_1^2).
\end{equation}

For $y \in V(\QQ)$, let
\begin{equation*}
  c_y = \alpha(\PP^1_\QQ) \left(\prod_p \lambda_p\omega_{p,y}\right)\omega_{\infty,y}
\end{equation*}
be Peyre's constant for each smooth fiber $\phi^{-1}(y) \cong \PP^1_\QQ$ as in \cite[\S 3.5]{BT98}. Then the leading constant in \eqref{eq:expected_asymptotic} is expected to be 
\begin{equation*}
  c = \sum_{y \in V(\QQ)} c_y.
\end{equation*}

\subsection{Tamagawa numbers}

To compute Peyre's constant $c_y$ for each smooth fiber of our Iitaka fibration, we start with the observation $\alpha(\PP^1_\QQ) = \frac 1 2$. To compute the local densities, we use the following chart of
\eqref{eq:fiber}:
\begin{equation*}
  \AAA^1_\QQ \to \phi^{-1}(y),\quad z_0\mapsto (y_0:1:1:1:y_1:1:1:1:1:1:z_0:1:-y_0z_0^2-y_1^5).
\end{equation*}
Then, for any place $v$ of $\QQ$ and $y = [y_0:y_1] \in V(\QQ)$ with coprime $y_0,y_1 \in \ZZ$, we have
\begin{align*}
  \omega_{v,y} &= \int_{\QQ_v} \frac{1}{(\max_{i=1,\dots,4}|H_i(y_0,1,1,1,y_1,1,\dots,1,z_0,1)|_v^{1/6})^\afr} \dd z_0\\
                 &= \int_{\QQ_v} \frac{1}{\max\{|y_0^3y_1^{10}z_0|_v,|(y_0z_0^2+y_1^5)^3|_v,|y_0^3y_1^6z_0^3|_v,|y_0^9z_0^3|_v\}^{1/3}} \dd z_0\\
                   &= \int_{\QQ_v} \frac{1}{\max\{|y_0^3y_1^{10}z_0|_v^{1/3},|y_0z_0^2+y_1^5|_v,|y_0y_1^2z_0|_v,|y_0^3z_0|_v\}} \dd z_0,
\end{align*}
where $H_i$ is the $i$-th monomial appearing in the definition of $H$
in \Cref{prop:param}, with $t_{13}$ expressed in terms of
$t_1,\dots,t_{12}$ using the torsor equation $g$; note that the factor
$\partial g/\partial t_{13} = t_4$ evaluates to $1$ in our chart.

\begin{lemma}\label{lem:p-adic_density}
  For all primes $p$ and $y \in V(\QQ)$, we have $\lambda_p = 1-p^{-1}$, and $\omega_{p,y}$ is as in \Cref{thm:main}.
  Furthermore, we have
  \begin{equation*}
    \prod_p \lambda_p\omega_{p,y} \ll_\epsilon |y_0|^{1/2+\epsilon}|y_1|^\epsilon.
  \end{equation*}
\end{lemma}

\begin{proof}
  Let $a=\lfloor v_p(y_0)/2\rfloor$, $b=v_p(y_1)$, $c=v_p(z_0)$. Let $M=p^{-m}$ (with $m \in \QQ$) be the denominator in the integral $\omega_{p,y}$. If $v_p(z_0)\ge 0$, then
  \begin{equation}\label{eq:M_if_z0_integer}
    M=
    \begin{cases}
        1, & b=0\text{ or } c=0,\\
        p^{-c}, & 5b\ge c>0,\\
        p^{-5b}, & c>5b>0.
    \end{cases}
  \end{equation}
  Indeed, for $b=0$ or $c=0$, we observe that $v_p(y_0^3z_0)=0$ if $v_p(y_0)=b=c=0$ or $b>c=0$ (since $(y_0;y_1)=1$ implies $v_p(y_0)=0$ in the latter case), and $v_p(y_0z_0^2+y_1^5)=0$ if $v_p(y_0)>b=c=0$ or $c>b=0$. As for the case $b,c>0$ (where $v_p(y_0)=0$ by $(y_0;y_1)=1$), we begin by analyzing $v_p(y_0z_0^2+y_1^5)\ge \min\{2c,5b\}$, with strict inequality possible only if $2c=5b$. When that happens, $v_p(y_0z_0^2+y_1^5)>2c>c=v_p(y_0^3z_0)$ and so the term
  $y_0z_0^2+y_1^5$ does not attain the minimal valuation. Hence 
  \[
  m=\min\left\{\tfrac{10}{3}b +\tfrac{1}{3}c,2c,5b,2b+c,c\right\}=\min\left\{5b,c\right\}.
  \]
  
  We next consider the case $v_p(z_0)=-k<0$. Defining $e=v_p(y_0y_1^{-5}z_0^2+1)$, we have
  \begin{equation*}
    M=
    \begin{cases}
      1, & k<a,\\
      1, & k=a,\ v_p(y_0)=2a+1 \text{ or }\legendre{-F}{p}=-1,\\
      p^{-e}, &k=a,\ v_p(y_0)=2a,\ \legendre{-F}{p}=1,\ e<a,\\
      p^{-a}, &k=a,\  v_p(y_0)=2a,\ \legendre{-F}{p}=1,\ e\ge a,\\
      p^{2k-v_p(y_0)}, & k>a.
    \end{cases}
  \end{equation*}
    To prove this, we first consider the case $k<a$. Note that we have $v_p(y_0)>0$ and so $b=0$. In addition, $v_p(y_0z_0^2)\ge 2a-2k>0=v_p(y_1^5)$,
    so $v_p(y_0z_0^2+y_1^5)=0$. Therefore,
    \[
    m=\min\left\{v_p(y_0)+\tfrac{1}{3}(-k),0,v_p(y_0)-k, 3v_p(y_0)-k\right\}=0.
    \]
    We next move to the case $k>a$. We have $v_p(y_0z_0^2)\le v_p(y_0)-2(a+1)<0=v_p(y_1^5)$, so $v_p(y_0z_0^2+y_1^5)=v_p(y_0)-2k$, and hence
    \begin{equation*}
    m=\min\left\{v_p(y_0)+\tfrac{10}{3}b+\frac{1}{3}(-k),v_p(y_0)-2k,v_p(y_0)+2b-k, 3v_p(y_0)-k\right\}=v_p(y_0)-2k,
    \end{equation*}
    where the last equality holds because $v_p(y_0),b,k\ge 0$. Last, we consider the case $0<k=a$ (which implies $b=0$). Here,
    \begin{multline*}
    m=\min\left\{v_p(y_0)+\tfrac{1}{3}(-k),v_p(y_0z_0^2+y_1^5),v_p(y_0)-k, 3v_p(y_0)-k\right\}\\=\min\left\{v_p(y_0z_0^2+y_1^5),v_p(y_0)-k\right\}
    \end{multline*}
    Again, we have to understand $v_p(y_0z_0^2+y_1^5)\ge \min\{v_p(y_0)-2k,0\}$,
    with strict inequality holding at most in the case $v_p(y_0)=2a=2k$. Therefore, if $v_p(y_0)=2a+1$ is odd, we have
    \[
     m=\min\left\{2a+1-2k,0,a+1\right\}=0.
    \]
    In the case $v_p(y_0)=2a$, the valuation $v_p(y_0z_0^2+y_1^5)$ is more complicated to understand. We observe that $p \nmid F$ because $v_p(y_0)=2a$ is even and $b=0$.
    We define $y_0'=y_0/p^{2a}$ and $z_0'=p^a z_0$, so
    that we have $y_0z_0^2=y_0'z_0'^2$ and $y_0',z_0'\in\ZZ_p^\times$.
    We can only have $\congr{y_0'z_0'^2+y_1^5}{0}{p}$ if $-y_0'^{-1}y_1^5$ is a square modulo $p$, which is equivalent to $-y_0'y_1$ being a square
    modulo $p$. Note that $y_0'y_1$ is the product of $F$ and a square prime to $p$, so we have
    \[
    \legendre{-y_0'y_1}{p}=\legendre{-F}{p}.
    \]
    If this Legendre symbol is $-1$, we obtain $M=1$. If it is $1$, we have 
  \begin{equation*}
      m=\min\{e,a\},
  \end{equation*}
  which depends not only on the valuation of $z_0$, but also on $z_0'\in\ZZ_p^\times$.

  To compute $\omega_{p,y}$, we split the integration domain $\QQ_p$ into pieces where the denominator $M$ of the integrand is constant; hence we need to know their volumes. When $v_p(y_0)=2a>0$ is even, we will have to consider the sets
  \begin{align*}
    V_{p,\ge}(a,E)&=\vol\{z_0 \in p^{-a}\ZZ_p^\times : e\ge E\},\\
    V_{p,=}(a,E)&=\vol\{z_0 \in p^{-a}\ZZ_p^\times : e=E\}
  \end{align*}
  for $E \ge 0$. Also recall that $p \nmid F$ in this case. If $E>0$ and $p$ is an odd prime, $r\in\ZZ_p^\times$ is a square modulo $p^E$ if and only if it is a square modulo $p$; in that case, it has exactly two square roots modulo $p^E$. Therefore,
  \[
  V_{p,\ge}(a,E)=
  \begin{cases}
  (1-\frac{1}{p})p^a,& E=0,\\
  2p^{a-E},& E>0,\ \legendre{-F}{p}=1,\\
  0,& E>0,\ \legendre{-F}{p}=-1,
  \end{cases}
  \]
  and hence
  \[
  V_{p,=}(a,E)=
  \begin{cases}
  (1-\frac 3 p)p^a,& E=0,\ \legendre{-F}{p}=1,\\
  (1-\frac{1}{p})p^a,& E=0,\ \legendre{-F}{p}=-1,\\
  2(1-\frac{1}{p})p^{a-E},& E>0,\ \legendre{-F}{p}=1,\\
  0,& E>0,\ \legendre{-F}{p}=-1.
  \end{cases}
  \]
  The case $p=2$ is more involved because $(\ZZ/2^E\ZZ)^\times\cong (\ZZ/2\ZZ)^{\indicator{E\ge 2}}\times(\ZZ/2^{\max\{0,E-2\}}\ZZ)$.
  In particular, squaring is 1:1 on $(\ZZ/2\ZZ)^\times$, is 2:1 on $(\ZZ/2^2\ZZ)^\times$, and is 4:1 on $(\ZZ/2^E\ZZ)^\times$ for $E\ge 3$; also recall that $F$ is odd. Therefore,
  \[
  V_{2,\ge}(a,E)=
  \begin{cases}
  (1-\frac{1}{2})2^a,& E=0,\\
  (1-\frac{1}{2})2^a,& E=1,\ \congrs{-F}{3}{4},\\
  0,& E\ge 2,\ \congrs{-F}{3}{4},\\
  (1-\frac{1}{2})2^a,& E\in\{1,2\},\ \congrs{-F}{5}{8},\\
  0,& E\ge 3,\ \congrs{-F}{5}{8},\\
  (1-\frac{1}{2})2^a,& E\in\{1,2\},\ \congrs{-F}{1}{8},\\
  4\cdot2^{a-E},& E\ge 3,\ \congrs{-F}{1}{8},
  \end{cases}
  \]
  and hence
  \[
  V_{2,=}(a,E)=
  \begin{cases}
  (1-\frac{1}{2})2^a,& E=1,\ \congrs{-F}{3}{4},\\
  0,& E\ne 1,\ \congrs{-F}{3}{4},\\
  (1-\frac{1}{2})2^a,& E=2,\ \congrs{-F}{5}{8},\\
  0,& E\ne 2,\ \congrs{-F}{5}{8},\\
  0,& E\in\{0,1,2\},\ \congrs{-F}{1}{8},\\
  4(1-\frac{1}{2})2^{a-E},& E\ge 3,\ \congrs{-F}{1}{8}.
  \end{cases}
  \]

  Now we are ready to compute the integral $\omega_{p,y}$ for arbitrary $p$. The hardest case is $v_p(y_0)=2a>0$, where
  \begin{equation*}
    \omega_{p,y} = \frac{1}{1}+\sum_{k=1}^{a-1} \frac{\left(1-\frac 1 p\right)p^k}{1}+\sum_{E=0}^{a-1}\frac{V_{p,=}(a,E)}{p^{-E}}+\frac{V_{p,\ge}(a,a)}{p^{-a}}+ \sum_{k=a+1}^\infty\frac{\left(1-\frac 1 p\right)p^k}{p^{2k-2a}}.
  \end{equation*}
  The other cases are significantly easier.

  Finally, we prove the upper bound for the Euler product. If $v_p(y_0)=v_p(y_1)=0$, then $\lambda_p\omega_{p,y} \le 1$. If $v_p(y_1)=b>0$, then
  \begin{equation*} 
    \lambda_p\omega_{p,y} \le 6b \le c(p^b)^\epsilon
  \end{equation*}
  for any $\epsilon >0$ and $c=\frac{6}{\epsilon e \log 2}$. Indeed, the function $f(x)=\log(6c^{-1}x)/x$ takes its maximum at $x=6^{-1}ce$, hence $\log(6c^{-1}b)/b \le 6c^{-1}e^{-1} = \epsilon \log 2 \le \epsilon \log p$, and hence $6b \le c(p^b)^\epsilon$. Therefore,
  \begin{equation*}
    \prod_{p \mid y_1} \lambda_p\omega_{p,y} \le \prod_{p \mid y_1}
    c(p^{v_p(y_1)})^\epsilon = c^{\omega(y_1)}|y_1|^\epsilon \ll_{\epsilon,\epsilon'} |y_1|^{\epsilon+\epsilon'},
  \end{equation*}
  where the implied constant depends on $c$ (and hence on $\epsilon$) and on $\epsilon'$. If $v_p(y_0)=2a>0$ or $v_p(y_0)=2a+1>0$, then
  \begin{equation*}
    \lambda_p\omega_{p,y} \le 3(a+1)p^a \le c(p^a)^{1+\epsilon}
  \end{equation*}
  for $p$ sufficiently large (depending on $\epsilon$), hence
  \begin{equation*}
    \prod_{p \mid y_0} \lambda_p\omega_{p,y} \le \prod_{p \mid y_0}
    c(p^{v_p(y_0)/2})^{1+\epsilon} = c^{\omega(y_0)}|y_0|^{1/2+\epsilon}
    \ll_{\epsilon,\epsilon'} |y_0|^{1/2+\epsilon+\epsilon'}.\qedhere
  \end{equation*}  
\end{proof}

\begin{lemma}\label{lem:real_density}
    For $y \in V(\QQ)$, the expected real density $\omega_{\infty,y}$ is as in \Cref{thm:main}. Furthermore,
    \begin{equation*}
        \omega_{\infty,y}
        \ll_\epsilon \frac{1}{|y_0|^{7/4-\epsilon}|y_1|^{5/4-\epsilon}}.
    \end{equation*}
\end{lemma}

\begin{proof}
   Let $y=[y_0:y_1]$ with coprime $y_0,y_1 \in \ZZ_{\ne 0}$. Let
    \begin{equation*}
    H_\infty(y_0,y_1,z_0,z_1) \coloneq 
    \max\{|y_0y_1^{10/3}z_0^{1/3}z_1^{5/3}|,|y_0z_0^2+y_1^5z_1^2|,
    |y_0y_1^2z_0z_1|,|y_0^3z_0z_1|\}^{1/2}.
  \end{equation*}
  By definition, and using the transformation $(z_0,z_1)=(z_0'z_1'^{-1},z_1'^2)$ in the third step and symmetry in the fourth step, we have
  \begin{align*}
    \omega_{\infty,y}
    &= \int_{\RR} \frac{\dd z_0}{H_\infty(y_0,y_1,z_0,1)^2}
      = \int_{H_\infty(y_0,y_1,z_0,1)^2z_1\le 1,\ z_1>0} \dd z_0 \dd z_1\\
    &= 2\int_{H_\infty(y_0,y_1,z_0',z_1') \le 1,\ z_1'>0} \dd z_0' \dd z_1'
      = \int_{H_\infty(y_0,y_1,z_0',z_1') \le 1} \dd z_0' \dd z_1',
  \end{align*}
  which agrees with the value in \Cref{thm:main}.

  To prove the upper bound, we must estimate the volume of the set of all $(z_0,z_1) \in \RR^2$ with $H_\infty(y_0,y_1,z_0,z_1) \le 1$. We claim that $|z_0| \le |2y_1^3|$ and $|z_1| \le |2y_0|$, while $|z_0z_1| \le |y_0|^{-7/4}|y_1|^{-5/4}$. Indeed, if $|z_0| > |2y_1^3|$, then $|y_0z_0^2| > |4y_0y_1^6| > |y_1^5|+1$. Using the second part of $H_\infty$, this implies $|y_1^5z_1^2| > |y_1^5|$, hence $|z_1| > 1$. But then $|z_0z_1| > 2$, contradicting the third part of $H_\infty$. If $|z_1| > |2y_0|$, we argue similarly. Finally, we observe that $|z_0z_1| \le |y_0y_1^2|^{-1}$ and $|z_0z_1| \le |y_0|^{-3}$ give the weighted average $|z_0z_1| \le (|y_0y_1^2|^{-1})^{5/8}(|y_0|^{-3})^{3/8} = |y_0|^{-7/4}|y_1|^{-5/4}$. Therefore,
  \begin{align*}
    \omega_{\infty,y} &\ll \int_{|z_0| \le |2y_1^3|,\ |z_1| \le |2y_0|,\
                        |z_0z_1| \le |y_0|^{-7/4}|y_1|^{-5/4}} \dd z_0 \dd z_1\\
    &\ll \int_{|z_0| \le |y_0|^{-7/8}|y_1|^{-5/8},\ |z_1| \le |y_0|^{-7/8}|y_1|^{-5/8}} \dd z_0
      \dd z_1 \\
    &+ \int_{|y_0|^{-7/8}|y_1|^{-5/8}}^{|2y_1^3|} \frac{\dd
      z_0}{|z_0||y_0|^{7/4}|y_1|^{5/4}} + \int_{|y_0|^{-7/8}|y_1|^{-5/8}}^{|2y_0|}
      \frac{\dd z_1}{|z_1||y_0|^{7/4}|y_1|^{5/4}}\\
    &\ll \frac{\log|2y_0y_1|}{|y_0|^{7/4}|y_1|^{5/4}}.\qedhere
  \end{align*}
\end{proof}

\begin{lemma}
  The infinite sum
  \begin{equation*}
    \sum_{y \in V(\QQ)} c_y
  \end{equation*}
  converges.
\end{lemma}

\begin{proof}
  The bounds in \Cref{lem:p-adic_density} and
  \Cref{lem:real_density} imply
  $c_y \ll_\epsilon |y_0|^{-5/4+2\epsilon}|y_1|^{-5/4+2\epsilon}$. Therefore,
  the sum over all coprime $(y_0,y_1) \in \ZZ_{\ne 0}^2$ converges.
\end{proof}

\section{Counting}\label{sec:counting}

We solve the counting problem on the universal torsor, completing the proof of \Cref{thm:main}.

\subsection{Points on the negative curves}

We start by observing that the rational points on the images of the three $(-1)$-curves of $\tS$ would dominate the total counting function:

\begin{lemma}\label{lem:points_on_lines}
  Each of $L_1, L_2, L_3$ as in \eqref{eq:lines} contains $\asymp B^4$ points of height $\le B$.
\end{lemma}

\begin{proof}
  Since the other curves are analogous up to a projectivity (which does not alter $\asymp$ estimates), it is enough to deal with $L_2$. We consider the affine chart 
  \begin{equation*}
      D_+(x_3)=\Spec \QQ[x_0/x_3^3, x_1/x_3^2,x_2/x_3]\cong \Spec \QQ[t_0,t_1,t_2],
  \end{equation*}
  which intersects $L_2$ in a dense open subset corresponding to $V(t_0,t_2)$. Hence it yields a birational map (which is an isomorphism because $L_2\cong \PP_\QQ(2,1)$ and $\PP^1_\QQ$ are both smooth)
  \begin{equation*}
    \varphi_5:L_2 \rightarrow \PP^1_\QQ,\qquad [x_1:x_3] \mapsto [x_1:x_3^2],
  \end{equation*}
  which pulls back $\OO_{\PP^1_\QQ}(1)$ to the restriction to $L_2$ of $-2K_S$. Since $\varphi_5$ is an isomorphism, it pulls back the canonical bundle $\omega_{\PP^1_\QQ}\cong \OO_{\PP^1_\QQ}(-2)$ of $\PP^1_\QQ$ to the canonical bundle of $L_2$, and so $-4K_S|_{L_2}+K_{L_2}=0$. Using the known case of Manin's conjecture for $\PP^1_\QQ$, we have $\asymp B^4$ points of height $\le B$ on $L_2$.
\end{proof}

\subsection{The first summation}

Next, we use the parameterization of rational points outside these curves on $S$ by integral points on the universal torsor $\Y$ above $\tSS$.
We sum over $t_{12}$ first (with dependent $t_{13}$) and over $t_{11}$ next.

By \Cref{prop:height}, we can fix a $c>0$ such that $\hcal(t_1,\ldots,t_{13})\le cB$ holds for all $t_1,\dots,t_{13} \in \RR$ satisfying $H(t_1,\ldots,t_{13})\le B$. Using the torsor equation \eqref{eq:Cox_relation}, we can eliminate $t_{13}$ from the height function $H(t_1,\dots,t_{13})$; we write $H(t_1,\dots,t_{12})$ for the resulting function. We use the same convention for $\hcal, \hcal_i, \hcal_{i_1,\dots,i_r}$ as in \eqref{eq:extremal_heights}.

For $q,R \in \ZZ_{\ne 0}$, we will encounter the arithmetic function
\begin{equation}\label{eq:def_w}
    w(q,R) \coloneq  \#\{c \in (\ZZ/|q|\ZZ)^\times : \congr{c^2}{R}{|q|}\}.
\end{equation}

\begin{lemma}\label{lem:w}
    If $(q;R)=1$, then $w(q,R)$ depends only on the squarefree part of $R$. For $n\ge 1$ and odd $p_0$, we have
    \begin{equation*}
        w(q,R)=\prod_p w(p^{v_p(q)},R),\ \  w(p_0^n,R)=1+\legendre{R}{p_0}, \ \  w(2^n,R)=2^{\min\{n,3\}-1}\cdot \indicator{\congrs{R}{1}{2^{\min\{n,3\}}}}.
    \end{equation*}
    Furthermore, $w(q,R) \ll 2^{\omega(q)}$, where $\omega(q)$ is the number of distinct primes dividing $q$.
\end{lemma}

\begin{proof}
    Square factors of $R$ coprime to $|q|$ can be absorbed into $c$. The Euler product is due to the Chinese remainder theorem. The evaluation at prime powers is obtained by the definition of the Legendre symbol and Hensel's lemma.
\end{proof}
  
\begin{lemma}\label{lem:first_summation}
  We have
  \begin{equation*}
    N_{U,H}(B) = \frac{1}{2^{10}}\sums{t_1,\dots,t_{11} \in \ZZ_{\ne 0}\\ \hcal_{2,3,4}(t_1,\dots,t_{11},1)\le cB} \theta_1(t_1,\dots,t_{11})V_1(t_1,\dots,t_{11};B) + O_\epsilon(B^{16/9+\epsilon}),
  \end{equation*}
  where
  \begin{align*}
        V_1(t_1,\dots,t_{11};B) &= \int_{H(t_1,\dots,t_{12})\le B} \frac{\dd t_{12}}{|t_4|},\\
    \theta_1(t_1,\dots,t_{11})   &=\prod_p \theta_{1,p}(t_1t_2^2t_3t_4^2,t_5\cdots t_{10};v_p(t_1),\dots,v_p(t_{11})),
  \end{align*}
  and, with $F$ the squarefree part of $y_0y_1$,
  \begin{equation*}
    \theta_{1,p}(y_0,y_1;e_1,\dots,e_{11})=
                                        \begin{cases}
                                          1, & \supp(\ee)=\emptyset,\{3\},\{5\},\\
                                          1-\frac 1 p, &
                                          \supp(\ee)=\{1\},\{6\},\dots,\{11\},\\
                                          &\{1,2\},\{2,3\},\{5,6\},\{6,7\},\{7,8\},\\
                                          &\{8,9\},\{9,10\},\{10,11\},\{1,11\},\\
                                          1-\frac{2+\legendre{-F}{p}}{p}, & \supp(\ee)=\{2\}, p\ne 2,\\
                                          1+\legendre{-F}{p}, & \supp(\ee)=\{4\}, p\ne 2,\\
                                          \left(1-\frac 1 p\right)\left(1+\legendre{-F}{p}\right), & \supp(\ee)=\{2,4\}, p\ne 2,\\
                                          1, & \supp(\ee)=\{4\}, p=2, e_4=1,\\
                                          2\cdot \indsquare{-F}{4}, & \supp(\ee)=\{4\}, p=2, e_4=2,\\
                                          4\cdot \indsquare{-F}{8}, & \supp(\ee)=\{4\}, p=2, e_4\ge 3,\\
                                          1-\indsquare{-F}{4}, & \supp(\ee)=\{2,4\}, p=2, e_4=1,\\
                                          2(\indsquare{-F}{4}-\indsquare{-F}{8}) , & \supp(\ee)=\{2,4\}, p=2, e_4=2,\\
                                          2\cdot\indsquare{-F}{8}, & \supp(\ee)=\{2,4\}, p=2, e_4\ge 3\\
                                          0, & \text{else}.
                                        \end{cases}
    \end{equation*}
\end{lemma}

\begin{proof}
    Our starting point is \Cref{prop:param}. Applying Möbius inversion to the coprimality conditions involving $t_{13}$, we obtain
  \begin{multline*}
    N_{U,H}(B) = \frac{1}{2^{10}} 
    \sums{t_1,\ldots,t_{12}\in\ZZ_{\neq 0}\\(t_i;t_j)=1\text{ if }E_i\cap E_j = \emptyset}\\
    \sum_{k\mid t_1t_2t_3t_5t_6t_9t_{10}t_{11}t_{12}}
    \mu(k)
    \#\bigwhere{t_{13}'\in\ZZ}{
      &t_1t_8t_9^3t_{10}^5t_{11}^2+t_3t_5^5t_6^3t_7t_{12}^2+t_4kt_{13}'=0\\
      &H(t_1,\dots,t_{12}) \le B
      }.
  \end{multline*}
  We observe that $p \mid kt_4$ and $p \mid t_1t_9t_{10}t_{11}$ implies $p \mid t_3t_5t_6t_7t_{12}$ by the equation, contradicting $(t_1t_9t_{10}t_{11};t_3t_5t_6t_7t_{12})=1$. Similarly, there is no prime dividing both $kt_4$ and $t_3t_5t_6t_{12}$. Hence the number of $t_{13}'$ is zero unless
  \[
    (kt_4;t_1t_3t_5t_6t_9t_{10}t_{11}t_{12})=1.
  \]
  Therefore, we can restrict the summation over $k$ to $k \mid t_2$ satisfying $(k;t_1t_3)=1$. Additionally, we turn the Cox relation into a congruence condition. Indeed, such $t_{13}'$ exists if and only if $\congr{t_1t_8t_9^3t_{10}^5t_{11}^2+t_3t_5^5t_6^3t_7t_{12}^2}{0}{kt_4}$, and when it exists it is unique. Defining $T_{12}=t_1t_2t_4t_6\cdots t_{11}$ as the product of the remaining variables that must be coprime to $t_{12}$, we obtain
   \begin{equation*}
    N_{U,H}(B) = \frac{1}{2^{10}} 
    \sums{t_1,\ldots,t_{11}\in\ZZ_{\neq 0}\\(t_i;t_j)=1\text{ if }E_i\cap E_j = \emptyset}
    \sums{k\mid t_2\\(k;t_1t_3)=1}\mu(k)
    \sums{t_{12}\in\ZZ_{\neq 0}\\(t_{12};T_{12})=1\\\congr{t_1t_8t_9^3t_{10}^5t_{11}^2+t_3t_5^5t_6^3t_7t_{12}^2}{0}{kt_4}\\H(t_1,\ldots,t_{12})\le B} 1.
  \end{equation*}
  Now we remove $(t_{12};T_{12})=1$ by another M\"obius inversion, giving
  \begin{equation*}
    N_{U,H}(B) = \frac{1}{2^{10}} 
    \sums{t_1,\ldots,t_{11}\in\ZZ_{\neq 0}\\(t_i;t_j)=1\text{ if }E_i\cap E_j = \emptyset}
    \sums{k\mid t_2\\(k;t_1t_3)=1}\mu(k)
    \sum_{k'\mid T_{12}}\mu(k')
    \sums{t_{12}\in k'\ZZ_{\neq 0}\\\congr{t_1t_8t_9^3t_{10}^5t_{11}^2+t_3t_5^5t_6^3t_7t_{12}^2}{0}{kt_4}\\H(t_1,\ldots,t_{12})\le B} 1.
  \end{equation*}
  The next step is to group the $t_{12}$ satisfying the congruence by their class modulo $kt_4$. Since $(t_9 t_{10} t_{11};t_2t_4)=1$, there exists a unique class $\rho$ modulo $kt_4$ such that
  \[\congr{t_{12}t_5^2t_6}{t_9t_{10}^2 t_{11}\rho}{kt_4}.\]
  In addition, we note that $p\mid (t_3t_5t_6t_{12};kt_4)$ implies that $p\mid t_1t_8t_9t_{10}$ via the congruence under the last sum, and so $p\mid (t_1t_8t_9t_{10};kt_4)=(k;t_1)$, and since our sum is restricted to $k\mid t_2, (k;t_1t_3)=1$, we have
  \begin{equation}\label{eq:coxrelgcd}
    (kt_4;t_1t_3t_5t_6t_9t_{10}t_{11}t_{12})=1,
  \end{equation}
  which implies $(\rho;kt_4)=1$. We therefore have
  \begin{multline*}
    N_{U,H}(B) = \frac{1}{2^{10}} 
    \sums{t_1,\ldots,t_{11}\in\ZZ_{\neq 0}\\(t_i;t_j)=1\text{ if }E_i\cap E_j = \emptyset\\\hcal_{2,3,4}(t_1,\ldots,t_{11},1)\le cB}
    \sums{k\mid t_2\\(k;t_1t_3)=1}\mu(k)
    \sum_{k'\mid T_{12}}\mu(k')\\
    \sums{1\le\rho\le |kt_4|\\(\rho;kt_4)=1\\\congr{t_1t_8t_9t_{10}+t_3t_5t_6t_7\rho^2}{0}{kt_4}}
    \#\bigwhere{t_{12}\in\ZZ_{\ne 0}}{
      &k'\mid t_{12}\\
      &\congr{t_{12}t_5^2t_6}{t_9t_{10}^2 t_{11}\rho}{kt_4}\\
      &H(t_1,\dots,t_{12}) \le B
      },
  \end{multline*}
  where the outermost sum can be restricted to $\hcal_{2,3,4}(t_1,\ldots,t_{11},1)\le cB$ because it is necessarily satisfied whenever our set of $t_{12}$ is nonempty.
  
  Note that $t_{12}$ (and hence its divisor $k'$) must be prime to $kt_4$ by \eqref{eq:coxrelgcd}. Hence, by the Chinese remainder theorem, the conditions $k'\mid t_{12}$ and $\congr{t_{12}t_5^2t_6}{t_9t_{10}^2 t_{11}\rho}{kt_4}$ determine exactly one residue class for $t_{12}$ modulo $kk't_4$. Furthermore, the condition $H(t_1,\dots,t_{12}) \le B$ defines a subset of $\RR$ that consists of at most two bounded closed intervals. Since $t_1t_3t_5\cdots t_{10}$ is coprime to $kt_4$ and has squarefree part $F$ as in the statement of our lemma, the sum over $\rho$ gives a factor $w(kt_4,-F)$ as in \Cref{lem:w}. Hence
  \begin{multline*}
    N_{U,H}(B) = \frac{1}{2^{10}} 
    \sums{t_1,\ldots,t_{11}\in\ZZ_{\neq 0}\\(t_i;t_j)=1\text{ if }E_i\cap E_j = \emptyset\\\hcal_{2,3,4}(t_1,\ldots,t_{11},1)\le cB}
    \sums{k\mid t_2\\(k;t_1t_3)=1}\mu(k)
    \sums{k'\mid T_{12}\\(k';kt_4)=1}\mu(k')\\
    w(kt_4,-F)
    \left(
    \int_{H(t_1,\ldots,t_{12})\le B}
    \frac{\dd t_{12}}{|kk't_4|}
      +O(1)
      \right).
  \end{multline*}
  
    We must bound the total contribution of the error term, namely
  \begin{equation*}
      \E_1 = \frac{1}{2^{10}} 
    \sums{t_1,\ldots,t_{11}\in\ZZ_{\neq 0}\\(t_i;t_j)=1\text{ if }E_i\cap E_j = \emptyset\\\hcal_{2,3,4}(t_1,\ldots,t_{11},1)\le cB}
    \sums{k\mid t_2\\(k;t_1t_3)=1}\mu(k)
    \sums{k'\mid T_{12}\\(k';kt_4)=1}\mu(k')
    w(kt_4,-F).
  \end{equation*}
  Here, $w(kt_4,-F) \ll 2^{\omega(kt_4)} \ll_\epsilon B^\epsilon$ by \Cref{lem:w} and the divisor bound, and similarly for the sums over $k,k'$. Note that the height restriction on $t_1,\dots,t_{11}$ implies $\hcal_2^{1/2}\hcal_3^{1/2}\hcal_4^{7/9} \ll B^{16/9}$ (which we use to estimate the sum over $t_{11}$) and $|t_1|,\dots,|t_{10}|\ll B^{10}$. In total,
  \begin{equation*}
      \E_1 \ll \sums{t_1,\ldots,t_{10}\in\ZZ_{\neq 0}\\\hcal_{2,3,4}(t_1,\ldots,t_{10},1,1)\le cB}\frac{B^{16/9+\epsilon}}{|t_1^{13/9}t_2^{17/9}t_3^{4/3}t_4t_5t_6^{10/9}t_7^{11/9}t_8^{4/3}t_9^{13/9}t_{10}^{14/9}|}\ll B^{16/9+\epsilon}(\log(B))^2.
  \end{equation*}

  Comparing the main term with the statement of our lemma, it remains to show that the arithmetic function
  \[
    A(t_1,\dots,t_{11},R)\coloneq
    \indicator{(t_i;t_j)=1\text{ if }E_i\cap E_j = \emptyset}
    \sums{k\mid t_2\\(k;t_1t_3)=1}\frac{\mu(k)}{k}
    \sums{k'\mid T_{12}\\(k';kt_4)=1}\frac{\mu(k')}{k'}
    w(kt_4,R)
  \]
  satisfies $A(t_1,\dots,t_{11},-F) = \theta_1(t_1,\dots,t_{11})$. By the Euler product for $w$ from \Cref{lem:w} and since the sums over $k,k'$ can be decomposed similarly, we obtain the Euler product
  \begin{equation*}
      A(t_1,\dots,t_{11},R) = \prod_p A(p^{v_p(t_1)}, \dots, p^{v_p(t_{11})},R).
  \end{equation*}
  From here, it is straightforward to evaluate $A$ in all combinations of prime powers allowed by the indicator function encoding our coprimality conditions corresponding to \Cref{fig:dynkin}.
\end{proof}

\subsection{The second summation}

Here, we will use the following version of Rankin's trick:

\begin{remark}\label{rmk:rankinstrick}
    For any $N\in\ZZ_{> 0}$ and $s,\epsilon\in\RR_{>0}$, we have
    \[\sums{h> 0\\p\mid h\Rightarrow p\mid N}h^{-s}=\prod_{p\mid N}\left(\sum_{j=0}^\infty p^{-js}\right)=\prod_{p\mid N}(1-p^{-s})^{-1}\le 2^{-\frac{\log(1-2^{-s})}{\log 2}{\omega(N)}}\ll_{s,\epsilon}N^{\epsilon}.\]
    In the case $s=0$, for any $B\in\RR_{>0}$, we have
    \[\sums{0< h\le B\\p\mid h\Rightarrow p\mid N}1\le \sums{0< h\le B\\p\mid h\Rightarrow p\mid N}\left(\frac{B}{h}\right)^{\frac{\epsilon}{2}}\le B^{\frac{\epsilon}{2}}\sums{h> 0\\p\mid h\Rightarrow p\mid N}h^{-\frac{\epsilon}{2}} \ll_{\epsilon}\max\{B,N\}^{\epsilon}.\]
\end{remark}
    
\begin{lemma}\label{lem:second_summation}
  We have
  \begin{multline*}
    N_{U,H}(B) = \frac{1}{2^{10}}\sums{t_1,\dots,t_{10} \in \ZZ_{\ne 0}\\}
    \theta_1(t_1,\ldots,t_{10},1)
    \sums{h\in\ZZ_{>0}\\p\mid h\Rightarrow p\mid t_1t_{10}\\(h;t_2\cdots t_9)=1\\}\frac{1}{h}
    \sums{d\in\ZZ_{>0}\\(d;t_1\cdots t_{10})=1} \frac{\mu(d)}{d^2}\\
    \sums{\beta\mid t_1\cdots t_{10}} \frac{\mu(\beta)}{\beta}
    V_2(t_1,\dots,t_{10};hd\beta;B) + O_\epsilon(B^{16/9+\epsilon}),
  \end{multline*}
  where
  \begin{align*}
    V_2(t_1,\dots,t_{10};\lambda;B) &= \ints{|t_{11}|\ge \lambda\\ \hcal_{2,3,4}(t_1,\ldots,t_{10},t_{11},1)\le cB} V_1(t_1,\dots,t_{10},t_{11};B) \dd t_{11}.
  \end{align*}
\end{lemma}
  
\begin{proof}
  We begin by observing that
  \begin{equation*}
    \theta_{1,p}(y_0,y_1;e_1,\dots,e_{11})=
    \begin{cases}
        \left(1-\frac{1}{p}\right)\theta_{1,p}(y_0,y_1;e_1,\dots,e_{10},0), & p\mid t_{11} \text{ and } p\nmid t_1\cdots t_{10},\\
        0, & p\mid t_{11} \text{ and } p\mid t_2\cdots t_9,\\
        \theta_{1,p}(y_0,y_1;e_1,\dots,e_{10},0), & \text{else.}
    \end{cases}
  \end{equation*}
  Next, let $h = \prod_{p \mid t_1t_{10}} p^{v_p(t_{11})}$ and $t_{11}'=t_{11}/h$. Since $\theta_{1}$ is nonzero only when $(t_{11};t_2\cdots t_9)=1$, we have
  \begin{multline*}
    N_{U,H}(B)=\frac{1}{2^{10}}
    \sums{t_1,\ldots,t_{10}\in\ZZ_{\ne 0}\\ {\hcal_{2,3,4}(t_1,\ldots,t_{10},1,1)\le cB}}
    \theta_1(t_1,\dots,t_{10},1)
    \sums{h\in\ZZ_{>0}\\p\mid h\Rightarrow p\mid t_1t_{10}\\(h;t_2\cdots t_9)=1\\h\le(cB)^{10/9}}\\
    \sums{t_{11}' \in \ZZ_{\ne 0}\\(t_{11}';t_1\cdots t_{10})=1\\ \hcal_{2,3,4}(t_1,\ldots,t_{10},ht_{11}',1)\le cB}
    \left(\prod_{p\mid t_{11}'}\left(1-\frac{1}{p}\right)\right)V_1(t_1,\ldots,t_{10},ht_{11}';B)
    +O_\epsilon(B^{16/9+\epsilon}).
  \end{multline*}
  Here, we could add the inequalities restricting the sums over $t_1,\dots,t_{10}$ and $h$ because otherwise, there is no nonzero integer $t_{11}'$ satisfying the condition involving $\hcal_{2,3,4}$.
  
  Next, we exploit the equality
\[
    \prod_{p\mid t_{11}'}\left(1-\frac{1}{p}\right)=\sum_{d\mid t_{11}'}\frac{\mu(d)}{d},
\]
define $t_{11}''=t_{11}'/d$ and double-count the pairs $(d;t_{11}')$ with $d\mid t_{11}'$ first and $t_{11}''$ second in order to obtain
\begin{multline*}
    N_{U,H}(B)=\frac{1}{2^{10}}
    \sums{t_1,\ldots,t_{10}\in\ZZ_{\ne 0}\\ {{\hcal_{2,3,4}(t_1,\ldots,t_{10},1,1)\le cB}}}
    \theta_1(t_1,\dots,t_{10},1)
    \sums{h\in \ZZ_{>0}\\p\mid h\Rightarrow p\mid t_1t_{10}\\(h;t_2\cdots t_9)=1\\{h\le(cB)^{10/9}}}\\
    \sums{d \in \ZZ_{>0}\\(d;t_1\cdots t_{10})=1\\d\le (cB)^{10/9}} \frac{\mu(d)}{d}
    \sums{t_{11}'' \in \ZZ_{\ne 0}\\(t_{11}'';t_1\cdots t_{10})=1\\ {\hcal_{2,3,4}(t_1,\ldots,t_{10},hdt_{11}'',1)\le cB}}
    V_1(t_1,\ldots,t_{10},hdt_{11}'';B)
    +O_\epsilon(B^{16/9+\epsilon}).
  \end{multline*}
  Removing $(t_{11}'';t_1\cdots t_{10})=1$ by Möbius inversion yields
  \begin{multline*}
    N_{U,H}(B)=\frac{1}{2^{10}}
    \sums{t_1,\ldots,t_{10}\in\ZZ_{\ne 0}\\ {{\hcal_{2,3,4}(t_1,\ldots,t_{10},1,1)\le cB}}}
    \theta_1(t_1,\dots,t_{10},1)
    \sums{h\in\ZZ_{>0}\\p\mid h\Rightarrow p\mid t_1t_{10}\\(h;t_2\cdots t_9)=1\\{h\le(cB)^{10/9}}}
    \sums{d\in\ZZ_{>0}\\(d;t_1\cdots t_{10})=1\\d\le (cB)^{10/9}} \frac{\mu(d)}{d}\\
    \sums{\beta\mid t_1\cdots t_{10}} \mu(\beta)
    \sums{t_{11}''' \in \ZZ_{\ne 0}\\{\hcal_{2,3,4}(t_1,\ldots,t_{10},hd\beta t_{11}''',1)\le cB}}
    V_1(t_1,\ldots,t_{10},hd\beta t_{11}''';B)
    +O_\epsilon(B^{16/9+\epsilon}).
  \end{multline*}
  Replacing the innermost sum by an integral (using \cite[Lemma~3.6]{DF14} for a uniform upper bound on the number of intervals where $V_1$ as a function in $t_{11}'''$ is continuously differentiable and monotone, and partial summation as in \cite[Lemma~3.1]{Der09} on each interval) gives
  \begin{multline*}
    N_{U,H}(B)=\frac{1}{2^{10}}
    \sums{t_1,\ldots,t_{10}\in\ZZ_{\ne 0}\\ {{\hcal_{2,3,4}(t_1,\ldots,t_{10},1,1)\le cB}}}
    \theta_1(t_1,\dots,t_{10},1)
    \sum_{\substack{h\in\ZZ_{>0}\\p\mid h\Rightarrow p\mid t_1t_{10}\\(h;t_2\cdots t_9)=1\\{h\le(cB)^{10/9}}}}
    \sums{d\in\ZZ_{>0}\\(d;t_1\cdots t_{10})=1\\d\le (cB)^{10/9}} \frac{\mu(d)}{d}\\
    \sums{\beta\mid t_1\cdots t_{10}} \mu(\beta)
    \ints{|t_{11}'''|\ge 1\\ \hcal_{2,3,4}(t_1,\ldots,t_{10},hd\beta t_{11}''',1)\le cB} V_1(t_1,\dots,t_{10},hd\beta t_{11}''';B) \dd t_{11}'''
    +O_\epsilon(B^{16/9+\epsilon})
    + \E_2,
  \end{multline*}
  with the additional error term
  \begin{multline*}
  \E_2\coloneq 
    \sums{t_1,\ldots,t_{10}\in\ZZ_{\ne 0}\\ {{\hcal_{2,3,4}(t_1,\ldots,t_{10},1,1)\le cB}}}
    \theta_1(t_1,\dots,t_{10},1)
    \sums{h\in\ZZ_{>0}\\p\mid h\Rightarrow p\mid t_1t_{10}\\(h;t_2\cdots t_9)=1\\{h\le(cB)^{10/9}}}\\
    \sums{d\in\ZZ_{>0}\\(d;t_1\cdots t_{10})=1\\d\le (cB)^{10/9}} \frac{\mu(d)}{d}
    \sums{\beta\mid t_1\cdots t_{10}} \mu(\beta)
    \sups{|t_{11}'''|\ge 1\\{\hcal_{2,3,4}(t_1,\ldots,t_{10},hd\beta t_{11}''',1)\le cB}}
    V_1(t_1,\ldots,t_{10},hd\beta t_{11}''';B).
\end{multline*}
  To bound this, we exploit the bound
  \[ \hcal_2^{1/4}\hcal_3^{11/12}\hcal_4^{1/2}=|t_1t_2^{4/3}t_3^{7/6}t_4^{1/2}t_5^{11/6}t_6^{5/3}t_7^{3/2}t_8^{4/3}t_9^{7/6}t_{10}t_{11}^{2/3}t_{12}|
  \ll B^{5/3}\]
  and obtain
  \[
  \sup_{|\substack{t_{11}'''}|\ge 1}|V_1(t_1,\ldots,t_{10},hd\beta t_{11}''';B)|\ll \frac{B^{5/3}}{|t_1t_2^{4/3}t_3^{7/6}t_4^{3/2}t_5^{11/6}t_6^{5/3}t_7^{3/2}t_8^{4/3}t_9^{7/6}t_{10}|}(hd\beta)^{-2/3}.
  \]
    We can therefore estimate $\E_2$ by
    \begin{align*}
        &\ll B^{5/3} \sums{t_1,\ldots,t_{10}\in\ZZ_{\ne 0}\\\hcal_{2,3,4}(t_1,\ldots,t_{10},1,1)\le cB} \theta_1(t_1,\dots,t_{10},1)
        \sums{h\in\ZZ_{>0}\\p\mid h\Rightarrow p\mid t_1t_{10}\\(h;t_2\cdots t_9)=1\\{h\le(cB)^{10/9}}}
        \sums{d\in\ZZ_{>0}\\(d;t_1\cdots t_{10})=1\\d\le (cB)^{10/9}} \frac{|\mu(d)|}{d}\\
        &\qquad\qquad\sums{\beta\mid t_1\cdots t_{10}} \frac{|\mu(\beta)|(hd\beta)^{-2/3}}
        {|t_1t_2^{4/3}t_3^{7/6}t_4^{3/2}t_5^{11/6}t_6^{5/3}t_7^{3/2}t_8^{4/3}t_9^{7/6}t_{10}|}\\
        &\ll_\epsilon B^{5/3+4\epsilon}
        \sums{t_1,\ldots,t_{10}\in\ZZ_{\ne 0}\\ {{\hcal_{2,3,4}(t_1,\ldots,t_{10},1,1)\le cB}}}
        \frac{1}{|t_1t_2^{4/3}t_3^{7/6}t_4^{3/2}t_5^{11/6}t_6^{5/3}t_7^{3/2}t_8^{4/3}t_9^{7/6}t_{10}|},
\end{align*}
using $(hd\beta)^{-2/3} \le 1$ and noting that $\theta_1$ and the sums over $d,\beta$ each contribute a factor $\ll_\epsilon B^\epsilon$; by Rankin's trick as in \Cref{rmk:rankinstrick}, also the sum over $h$ contributes $\ll_\epsilon B^\epsilon$.
Note that all the exponents in the denominator are at least $1$ (with only two being exactly $1$), hence the error term in the second summation is
\[
\E_2 \ll_\epsilon B^{5/3+4\epsilon} (\log B)^2,
\]
which is smaller than the error term we already had from the first summation.

In the main term, we transform the integral over $t_{11}'''$ using the substitution $t_{11}=hd\beta t_{11}'''$, which shows that
 \begin{multline*}
    N_{U,H}(B) = \frac{1}{2^{10}}\sums{t_1,\dots,t_{10} \in \ZZ_{\ne 0}\\\hcal_{2,3,4}(t_1,\ldots,t_{10},1,1)\le cB} 
    \theta_1(t_1,\ldots,t_{10},1)
    \sums{h\in\ZZ_{>0}\\p\mid h\Rightarrow p\mid t_1t_{10}\\(h;t_2\cdots t_9)=1\\h\le(cB)^{10/9}} \frac{1}{h}
    \sums{d\in\ZZ_{>0}\\(d;t_1\cdots t_{10})=1\\d\le (cB)^{10/9}} \frac{\mu(d)}{d^2}\\
    \sums{\beta\in\ZZ_{>0}\\\beta\mid t_1\cdots t_{10}} \frac{\mu(\beta)}{\beta}
    V_2(t_1,\dots,t_{10};hd\beta;B) + O_\epsilon(B^{16/9+\epsilon}).
  \end{multline*}
  We observe that we may remove the inequalities restricting the first three sums. Indeed, if one of them does not hold, there is no $|t_{11}| \ge hd\beta$ satisfying the condition $\hcal_{2,3,4}(t_1,\ldots,t_{10},t_{11},1)\le cB$ in $V_2$.
\end{proof}

\begin{lemma}\label{lem:extract_B^2}
    We have
    \begin{equation*}
        N_{U,H}(B)=\frac{1}{2^{10}}\sum_{t_1,\dots,t_{10} \in \ZZ_{\ne 0}} \theta_2(t_1,\dots,t_{10})V_2'(t_1,\dots,t_{10};1)B^2 + O_\epsilon(B^{2-1/369+\epsilon}),    
    \end{equation*}
    where
    \begin{align*}
        V_2'(t_1,\dots,t_{10};B) &= \int_{t_{11} \in \RR} V_1(t_1,\dots,t_{11};B) \dd t_{11},\\
        \theta_2(t_1,\dots,t_{10}) &= \prod_p \theta_{2,p}(t_1t_2^2t_3t_4^2,t_5\cdots t_{10};v_p(t_1),\dots,v_p(t_{10})),
    \end{align*}
    and, with $F$ the squarefree part of $y_0y_1$,
    \begin{equation*}
        \theta_{2,p}(y_0,y_1;e_1,\dots,e_{10}) =
        \begin{cases}
            1-\frac{1}{p^2}, & \supp(\ee)=\emptyset,\\
            1-\frac 1 p, & \supp(\ee)=\{1\},\{3\},\{5\},\{10\},\\
            \left(1-\frac 1 p\right)^2, & \supp(\ee)=\{6\},\dots,\{9\},\{1,2\},\\
                                        &\{2,3\},\{5,6\},\dots,\{9,10\},\\
            \left(1-\frac 1 p\right)\left(1-\frac{2+\legendre{-F}{p}}{p}\right), & \supp(\ee)=\{2\}, p\ne 2,\\
            \left(1-\frac 1 p\right)\left(1+\legendre{-F}{p}\right), & \supp(\ee)=\{4\}, p\ne 2,\\
            \left(1-\frac 1 p\right)^2\left(1+\legendre{-F}{p}\right), & \supp(\ee)=\{2,4\}, p\ne 2,\\
            \frac 1 2, & \supp(\ee)=\{4\}, p=2, e_4=1,\\
            \indsquare{-F}{4} , & \supp(\ee)=\{4\}, p=2, e_4=2,\\
            2\cdot \indsquare{-F}{8} , & \supp(\ee)=\{4\}, p=2, e_4\ge 3,\\
            \frac 1 2(1-\indsquare{-F}{4}) , & \supp(\ee)=\{2,4\}, p=2, e_4=1,\\
            \indsquare{-F}{4}-\indsquare{-F}{8} , & \supp(\ee)=\{2,4\}, p=2, e_4=2,\\
            \indsquare{-F}{8}, & \supp(\ee)=\{2,4\}, p=2, e_4\ge 3,\\
            0, & \text{else}.
        \end{cases}
  \end{equation*}
\end{lemma}

\begin{proof}
    To replace $V_2$ in \Cref{lem:second_summation} by $V_2'$, we must remove the two conditions on $t_{11}$ up to a satisfactory error term.
  The difference between $V_2(t_1,\dots,t_{10};hd\beta;B)$ and $V_2'(t_1,\dots,t_{10};B)$ is
  \[
  \ll \int_{|t_{11}| < hd\beta} V_1(t_1,\dots,t_{11};B)\dd t_{11}+\int_{\hcal_{2,3,4}(t_1,\ldots,t_{11},1)> cB}V_1(t_1,\ldots,t_{11};B)\dd t_{11}.
  \]
  
  The first integral is bounded by
  \begin{align*}
    &\ll \int_{|t_{11}| < hd\beta} \frac{B^{19/10}}{|t_1^{27/20}t_2^{9/5}t_3^{7/5}t_4^{17/20+1}t_5^{8/5}t_6^{31/20}t_7^{3/2}t_8^{29/20}t_9^{7/5}t_{10}^{27/20}t_{11}^{9/10}|} \dd t_{11}\\
    &\ll \frac{B^{19/10}}{|t_1^{27/20}t_2^{9/5}t_3^{7/5}t_4^{17/20+1}t_5^{8/5}t_6^{31/20}t_7^{3/2}t_8^{29/20}t_9^{7/5}t_{10}^{27/20}|}(hd\beta)^{1/10},
  \end{align*}
  where we estimate $V_1$ using $\hcal_2^{17/40}\hcal_3^{4/5}\hcal_4^{27/40}$.
  The total contribution is
  \begin{multline}\label{eq:head}
     \ll
        \sums{t_1,\dots,t_{10} \in \ZZ_{\ne 0}}
        \theta_1(t_1,\ldots,t_{10},1)
        \sums{h\in\ZZ_{>0}\\p\mid h\Rightarrow p\mid t_1t_{10}\\(h;t_2\cdots t_9)=1}\frac{1}{h^{9/10}}
        \sums{d\in\ZZ_{>0}\\(d;t_1\cdots t_{10})=1} \frac{|\mu(d)|}{d^{19/10}}\\
        \sums{\beta\mid t_1\cdots t_{10}}\frac{|\mu(\beta)|}{\beta^{9/10}}
        \frac{B^{19/10}}{|t_1^{27/20}t_2^{9/5}t_3^{7/5}t_4^{17/20+1}t_5^{8/5}t_6^{31/20}t_7^{3/2}t_8^{29/20}t_9^{7/5}t_{10}^{27/20}|}
        \ll_\epsilon B^{19/10 + \epsilon},
    \end{multline}
    using $\theta_1 \ll_\epsilon (t_2t_4)^\epsilon$ and bounding the sum over $h$ by $\ll_\epsilon (t_1t_{10})^\epsilon$, the sum over $d$ by $\ll 1$, and the sum over $\beta$ by $\ll_\epsilon (t_1\cdots t_{10})^\epsilon$; these factors do not affect the convergence of the sum over $t_1,\dots,t_{10}$.
  
  Next, we bound the contribution of the second integral. This time, we choose a bound of the form
  \begin{equation}\label{eq:shapetail}
  |t_1^{\alpha_1}\cdots t_4^{\alpha_4-(1-\kappa)}\cdots t_{10}^{\alpha_{10}}t_{11}^{1+\kappa} t_{12}^{1-\kappa}| \ll B^2
  \end{equation}
  where there exists a $\gamma>0$ such that $\alpha_i\ge1+\gamma$ for all $i$, and with $\kappa > 0$. This yields the bound
  \begin{align*}
    &\int_{\hcal_{2,3,4}(t_1,\ldots,t_{11},1)>cB} V_1(t_1,\dots,t_{11};B)\dd t_{11}\\
    \ll{}& \sum_{i\in\{2,3,4\}}\int_{\hcal_i(t_1,\ldots,t_{11},1)>cB} 
    \left(\frac{B^2}{|t_1^{\alpha_1}\cdots t_{10}^{\alpha_{10}}t_{11}^{1+\kappa}|}\right)^{1/(1-\kappa)}
    \dd t_{11}
  \end{align*}
  To bound these integrals, by \eqref{eq:extremal_heights}, we note that, for each $i$, there are $s_1,\dots,s_{10}\ge 0$ and $\lambda \ge \frac{10}{9}$ such that $\hcal_i(t_1,\ldots,t_{11},1)>cB$ is equivalent to
  \begin{equation*}
      |t_{11}| \ge r_i \coloneq \frac{(cB)^{\lambda}}{t_1^{s_1}\cdots t_{10}^{s_{10}}}.
  \end{equation*}
  Defining $s_0$ as the maximum of $s_1,\dots,s_{10}$ for $i \in \{2,3,4\}$, the integral above is
  \[
  \ll_\kappa \left(\frac{B^2}{|t_1^{\alpha_1}\cdots t_{10}^{\alpha_{10}}|}\right)^{1/(1-\kappa)}
    \sum_{i\in\{2,3,4\}}
    \left[ - t_{11}^{-\frac{2\kappa}{1-\kappa}}\right]_{r_i}^{\infty}\ll
    \frac{B^{2-\frac{2\kappa}{9(1-\kappa)}}}{|t_1\cdots t_{10}|^{\frac{1+\gamma-2\kappa s_0}{1-\kappa}}}
  \]
  which in turn (with the same bounds for the intermediate sums as for the previous estimations of error terms) yields
   \begin{multline}\label{eq:tail}
        \sums{t_1,\dots,t_{10} \in \ZZ_{\ne 0}} 
        \theta_1(t_1,\ldots,t_{10},1)
        \sums{h\in\ZZ_{>0}\\p\mid h\Rightarrow p\mid t_1t_{10}\\(h;t_2\cdots t_9)=1}\frac{1}{h}
        \sums{d\in\ZZ_{>0}\\(d;t_1\cdots t_{10})=1} \frac{|\mu(d)|}{d^2}\\
        \sums{\beta\mid t_1\cdots t_{10}} \frac{|\mu(\beta)|}{\beta}
        \int_{\hcal_{2,3,4}(t_1,\ldots,t_{11},1)>cB}
        \int_{H(t_1,\ldots,t_{12})\le B}\frac{\dd t_{12}}{|t_4|}\dd t_{11}
        \ll_{\gamma,\kappa,\epsilon}B^{2-\frac{2\kappa}{9(1-\kappa)}+\epsilon}
    \end{multline}
    whenever $(1+\gamma-2\kappa s_0)/(1-\kappa)>1$. For all $\delta_1 \in (0,1/2)$ and $\delta \in (0,\delta_1/2)$, the height bound $\hcal_2^{1-2\delta_1+\delta}\hcal_3^{1/2+\delta_1-2\delta}\hcal_4^{1/2+\delta_1+\delta}$ is of the shape required in $\eqref{eq:shapetail}$ with $\kappa=6 \delta/5$ and $\gamma=\min\{2\delta_1-4\delta, 1-2\delta_1+2\delta/5\}$. In addition, $s_0=20$ (due to $t_5$ in $\hcal_3$), so the condition involving the $s_0$ is satisfied when $2\cdot 20\cdot 6\delta/5 \le \min\{2\delta_1-4\delta, 1-2\delta_1+2\delta/5\}$. Optimizing this, we obtain $\delta= 5/498$, $\delta_1=65/249$, with $\kappa = 1/83$, $\gamma = 40/83$. Then
    \[
        \eta \coloneq \frac{2\kappa}{9(1-\kappa)}=\frac{1}{369}.
    \]
    This allows us to estimate $\eqref{eq:tail}$ as $\ll_\epsilon B^{2-\eta+\epsilon}$.
    
    Combining this with \eqref{eq:head}, we obtain
    \begin{multline*}
        N_{U,H}(B)=\frac{1}{2^{10}}
        \sums{t_1,\dots,t_{10} \in \ZZ_{\ne 0}} 
        \theta_1(t_1,\ldots,t_{10},1)
        \sums{h\in\ZZ_{>0}\\p\mid h\Rightarrow p\mid t_1t_{10}\\(h;t_2\cdots t_9)=1}\frac{1}{h}\\
        \sums{d\in\ZZ_{>0}\\(d;t_1\cdots t_{10})=1} \frac{\mu(d)}{d^2}
        \sums{\beta\mid t_1\cdots t_{10}} \frac{\mu(\beta)}{\beta}
        V_2'(t_1,\dots,t_{10};B)
        +O_{\epsilon}(B^{2-\eta +\epsilon}).
    \end{multline*}
    
    Next, we remove the dependency on $B$ from the real integrals: the equation
    \begin{equation*}
        V_2'(t_1,\dots,t_{10};B) = V_2'(t_1,\dots,t_{10};1)B^2
    \end{equation*}
    can be shown using the transformation $(t_{11},t_{12})\mapsto (Bt_{11},Bt_{12})$. To complete the proof, we rephrase the leading constant as
    \begin{align*}
        &\theta_1(t_1,\ldots,t_{10},1)
        \sums{h\in\ZZ_{>0}\\p\mid h\Rightarrow p\mid t_1t_{10}\\(h;t_2\cdots t_9)=1}\frac{1}{h}
        \sums{d\in\ZZ_{>0}\\(d;t_1\cdots t_{10})=1} \frac{\mu(d)}{d^2}
        \sum_{\beta\mid t_1\cdots t_{10}} \frac{\mu(\beta)}{\beta}\\
    ={}&\theta_1(t_1,\ldots,t_{10},1)
        \prods{p\mid t_1t_{10}\\p\nmid t_2\cdots t_9}\left(1-\frac{1}{p}\right)^{-1}
        \prod_{p\nmid t_1\cdots t_{10}}\left(1-\frac{1}{p^2}\right)
        \prod_{p\mid t_1\cdots t_{10}}\left(1-\frac{1}{p}\right)\\
    ={}&\theta_1(t_1,\ldots,t_{10},1)
        \prod_{p\nmid t_1\cdots t_{10}}\left(1-\frac{1}{p^2}\right)
        \prod_{p\mid t_2\cdots t_9}\left(1-\frac{1}{p}\right),
    \end{align*}
    which agrees with $\theta_2(t_1,\dots,t_{10})$.
\end{proof}

\subsection{Identification of the fiber constants}

We compare the outcome of the second summation to the expected asymptotic formula as in \Cref{sec:expected}.

\begin{lemma}\label{lem:write_as_fibration}
    We have
  \begin{equation*}
    N_{U,H}(B) = \frac{1}{2^{10}} \sums{(y_0,y_1) \in \ZZ_{\ne 0}^2\\(y_0;y_1)=1} \theta_3(y_0,y_1)V_3(y_0,y_1)B^2 + O_\epsilon(B^{2-1/369+\epsilon})
  \end{equation*}
  where
  \begin{align*}
    V_3(y_0,y_1) &\coloneq  \int_{H(y_0,1,1,1,y_1,1,1,1,1,1,z_0,z_1)\le 1} \dd z_0 \dd z_1 = \omega_{\infty,[y_0:y_1]},\\
    \theta_3(y_0,y_1) &\coloneq  \sums{t_2,t_3,t_4,t_6,\dots,t_{10} \in \ZZ_{\ne 0}\\t_2^2t_3t_4^2 \mid y_0\\t_6\cdots t_{10} \mid y_1} \theta_2\left(\frac{y_0}{t_2^2t_3t_4^2},t_2,t_3,t_4,\frac{y_1}{t_6\cdots t_{10}},t_6,\dots,t_{10}\right) 
    |t_2t_4|.
  \end{align*}
\end{lemma}

\begin{proof}
  Applying the change of variables
  \begin{align*}
    y_0\coloneq t_1t_2^2t_3t_4^2, \quad &z_0\coloneq t_2^{-1}t_3^{-1/2}t_4^{-3/2}t_6^{1/2}t_7t_8^{3/2}t_9^2t_{10}^{5/2}t_{11},\\
    y_1\coloneq t_5\cdots t_{10},\quad &z_1\coloneq t_3^{1/2}t_4^{-1/2}t_6^{-1/2}t_7^{-1}t_8^{-3/2}t_9^{-2}t_{10}^{-5/2}t_{12},
  \end{align*}
  to $V_2'$, we get
  \begin{equation*}
    V_2'(t_1,\ldots,t_{10};1)= 
    \int_{H(y_0,1,1,1,y_1,1,1,1,1,1,z_0,z_1)\le 1} \frac{|t_2 t_4^2|}{|t_4|}\dd z_0 \dd z_1=|t_2t_4|V_3(y_0,y_1).
  \end{equation*}
  Note that the coprimality conditions imply $(y_0;y_1)=1$. To compare $V_3(y_0,y_1)$ with $\omega_{\infty,[y_0:y_1]}$, it is enough to observe that the definitions of $H_\infty$ in \Cref{lem:real_density} and $H$ in \Cref{prop:param} are compatible.
\end{proof}

We rewrite $\theta_3$ as the Euler product
\begin{equation*}
  \theta_3(y_0,y_1) = 2^8\prod_p \theta_{3,p}(y_0,y_1),
\end{equation*}
where
\begin{equation*}
  \theta_{3,p}(y_0,y_1)\coloneq \sums{e_1,\dots,e_{10} \in \ZZ_{\ge 0}\\e_1+2e_2+e_3+2e_4=v_p(y_0)\\e_5+\dots+e_{10}=v_p(y_1)} \theta_{2,p}(y_0,y_1;e_1,\dots,e_{10})p^{e_2+e_4}.
\end{equation*}
These Euler factors agree with $\lambda_p\omega_{p,y}$ from \Cref{thm:main} and \Cref{lem:p-adic_density}:

\begin{lemma}\label{lem:compare_p-adic_density}
  For $y=[y_0:y_1] \in V(\QQ)$ with $(y_0;y_1)=1$ and $p$ prime, $\theta_{3,p}(y_0,y_1) = \lambda_p\omega_{p,y}$.
\end{lemma}

\begin{proof}
  We compare $\theta_{3,p}$ to $\omega_{p,y}$ as in \Cref{lem:p-adic_density}, considering each of the seven cases of that result separately, depending on $v_p(y_0),v_p(y_1)$ and the parity of $p$.

  The most interesting case is $v_p(y_0)=2a>0$ even and $v_p(y_1)=0$. Here,
  \begin{align*}
    \theta_{3,p}(y_0,y_1)
    &= \sums{e_1,\dots,e_4 \in \ZZ_{\ge 0}\\e_1+2e_2+e_3+2e_4=2a} \theta_{2,p}(y_0,y_1;e_1,\dots,e_4,0,\dots,0)p^{e_2+e_4}.
  \end{align*}
  In fact, the only supports of the vector $(e_1,\dots,e_4)$ giving a nonzero contribution are the singletons $\{1\},\{2\},\{3\},\{4\}$ and the pairs $\{1,2\}$, $\{2,3\}$, $\{2,4\}$ (which occur for $e_2=1,\ldots,a-1$, with $e_4=a-e_2$ in the third case).
  
  Recall $\theta_{2,p}$ from \Cref{lem:extract_B^2}, with $F$ the squarefree part of $y_0y_1$. If $p$ is odd, the singletons contribute
  \begin{equation*}
      \left(1-\frac{1}{p}\right)\left(1+\left(1-\frac{2+\legendre{-F}{p}}{p}\right)p^a+1+\left(1+\legendre{-F}{p}\right)p^a\right),
  \end{equation*}
  and the pairs contribute
  \begin{equation*}
      2\sum_{e_2=1}^{a-1}\left(1-\frac{1}{p}\right)^2 p^{e_2}
      +\sum_{e_2=1}^{a-1}\left(1-\frac{1}{p}\right)^2\left(1+\legendre{-F}{p}\right)p^{e_2+(a-e_2)}.
  \end{equation*}
  In total, this is
  \begin{equation*}
      \left(1-\frac 1 p\right) 
      p^a\left(1+\frac 1 p+a\left(1-\frac 1 p\right)\left(\legendre{-F}{p}+1\right)\right).
  \end{equation*}
  
    Dealing with the case $p=2$ requires distinguishing whether $-F$ is a square modulo $4$ or $8$. First, assume that $-F$ is a square modulo $8$. The four singletons contribute
  \begin{equation*}
     \left(1-\frac{1}{2}\right) + 0 + \left(1-\frac{1}{2}\right) + \left(\indicator{a=1}+2^2\indicator{a=2}+2^{a+1}\indicator{a\ge 3}\right),
  \end{equation*}
    while the three pairs contribute 
    \begin{equation*}
          2\left(1-\frac{1}{2}\right)^2\sum_{e_2=1}^{a-1}2^{e_2}+\indicator{a\ge 4}\cdot \sum_{e_4=3}^{a-1}2^a;
    \end{equation*}
    for $\{2,4\}$, note that only $e_4\ge 3$ makes a contribution, so that $a \ge 4$ is required. In total, this is
    \begin{equation*}
        \left(1-\frac 1 2\right)(2^{a}+2^{a+1}\max\{0,a-3\}+2^{2a+2-\max\{a,3\}}) = \left(1-\frac 1 2\right)2^a(2a-\indicator{a\ge 2}) = \lambda_2 \omega_{2,y}.
    \end{equation*}
    
    The two cases where $-F$ is not a square modulo $8$, but may or may not be a square modulo $4$, are similar, but easier; the same is true for $v_p(y_0)$ odd, for $v_p(y_1)>0$, and for $v_p(y_0)=v_p(y_1)=0$. In every case, we obtain the values given in \Cref{thm:main} and \Cref{lem:p-adic_density}.
\end{proof}

\begin{proof}[Proof of \Cref{thm:main}]
  By \Cref{lem:write_as_fibration} and \Cref{lem:compare_p-adic_density}, we have
  \begin{align*}
    N_{U,H}(B) &= \frac{2^8}{2^{10}} \sums{(y_0,y_1) \in \ZZ_{\ne 0}^2\\(y_0;y_1)=1} \left(\prod_p \lambda_p\omega_{p,[y_0:y_1]}\right) \omega_{\infty,[y_0:y_1]} B^2 + O_{\epsilon}(B^{2-1/369+\epsilon})\\
    &=\frac{1}{2} \sum_{y \in \PP^1(\QQ) \setminus \{[0:1],[1:0]\}} \left(\prod_p \lambda_p\omega_{p,y}\right) \omega_{\infty,y} B^2 + O_{\epsilon}(B^{2-1/369+\epsilon})
  \end{align*}
  since every $y \in \PP^1(\QQ)$ has precisely two coprime
  representatives $(y_0,y_1) \in \ZZ^2$.
\end{proof}

\bibliographystyle{alpha}

\bibliography{manin_index2}

\newcommand{\etalchar}[1]{$^{#1}$}
\begin{thebibliography}{DHH{\etalchar{+}}15}

\bibitem[ADHL15]{ADHL}
I.~Arzhantsev, U.~Derenthal, J.~Hausen, and A.~Laface.
\newblock {\em Cox rings}, volume 144 of {\em Cambridge Studies in Advanced
  Mathematics}.
\newblock Cambridge University Press, Cambridge, 2015.

\bibitem[AN88]{AN88}
V.~A. Alekseev and V.~V. Nikulin.
\newblock Classification of del {P}ezzo surfaces with log-terminal
  singularities of index {$\leq 2$}, involutions on {$K3$} surfaces, and
  reflection groups in {L}obachevski\u i\ spaces.
\newblock In {\em Lectures in mathematics and its applications, {V}ol. 2, {N}o.
  2 ({R}ussian)}, pages 51--150. Ross. Akad. Nauk, Inst. Mat. im. Steklova
  (MIAN), Moscow, 1988.

\bibitem[AN06]{AN06}
V.~Alexeev and V.~V. Nikulin.
\newblock {\em Del {P}ezzo and {$K3$} surfaces}, volume~15 of {\em MSJ
  Memoirs}.
\newblock Mathematical Society of Japan, Tokyo, 2006.

\bibitem[BB11]{BB11}
R.~de~la Bret{\`e}che and T.~D. Browning.
\newblock Manin's conjecture for quartic del {P}ezzo surfaces with a conic
  fibration.
\newblock {\em Duke Math. J.}, 160(1):1--69, 2011.

\bibitem[BB13]{BB13}
S.~Baier and T.~D. Browning.
\newblock Inhomogeneous cubic congruences and rational points on del {P}ezzo
  surfaces.
\newblock {\em J. Reine Angew. Math.}, 680:69--151, 2013.

\bibitem[BBD07]{BBD07}
R.~de~la Bret{\`e}che, T.~D. Browning, and U.~Derenthal.
\newblock On {M}anin's conjecture for a certain singular cubic surface.
\newblock {\em Ann. Sci. \'Ecole Norm. Sup. (4)}, 40(1):1--50, 2007.

\bibitem[BBDG24]{BBDG1}
V.~Blomer, J.~Br\"udern, U.~Derenthal, and G.~Gagliardi.
\newblock The {M}anin-{P}eyre conjecture for smooth spherical {F}ano varieties
  of semisimple rank one.
\newblock {\em Forum Math. Sigma}, 12:Paper No. e11, 93, 2024.

\bibitem[BBP12]{BBP12}
R.~de~la Bret{\`e}che, T.~D. Browning, and E.~Peyre.
\newblock On {M}anin's conjecture for a family of {C}h\^atelet surfaces.
\newblock {\em Ann. of Math. (2)}, 175(1):297--343, 2012.

\bibitem[BD25]{BD25}
C.~Bernert and U.~Derenthal.
\newblock Points of bounded height on quintic del {P}ezzo surfaces over number
  fields.
\newblock {\em Adv. Math.}, 482:Paper No. 110561, 41, 2025.

\bibitem[BF04]{BF04}
R.~de~la Bret{\`e}che and {\'E}.~Fouvry.
\newblock L'\'eclat\'e du plan projectif en quatre points dont deux
  conjugu\'es.
\newblock {\em J. reine angew. Math.}, 576:63--122, 2004.

\bibitem[BM90]{BM90}
V.~V. Batyrev and Yu.~I. Manin.
\newblock Sur le nombre des points rationnels de hauteur born\'e des
  vari\'et\'es alg\'ebriques.
\newblock {\em Math. Ann.}, 286(1-3):27--43, 1990.

\bibitem[Bre02]{Bre02}
R.~de~la Bret{\`e}che.
\newblock Nombre de points de hauteur born\'ee sur les surfaces de del {P}ezzo
  de degr\'e 5.
\newblock {\em Duke Math. J.}, 113(3):421--464, 2002.

\bibitem[BT98a]{BT98toric}
V.~V. Batyrev and Yu. Tschinkel.
\newblock Manin's conjecture for toric varieties.
\newblock {\em J. Algebraic Geom.}, 7(1):15--53, 1998.

\bibitem[BT98b]{BT98}
V.~V. Batyrev and Yu. Tschinkel.
\newblock Tamagawa numbers of polarized algebraic varieties.
\newblock Number 251, pages 299--340. 1998.
\newblock Nombre et r\'{e}partition de points de hauteur born\'{e}e (Paris,
  1996).

\bibitem[CLT02]{CT02}
A.~Chambert-Loir and Yu. Tschinkel.
\newblock On the distribution of points of bounded height on equivariant
  compactifications of vector groups.
\newblock {\em Invent. Math.}, 148(2):421--452, 2002.

\bibitem[CTS87]{CTS87}
J.-L. Colliot-Th\'{e}l\`ene and J.-J. Sansuc.
\newblock La descente sur les vari\'{e}t\'{e}s rationnelles. {II}.
\newblock {\em Duke Math. J.}, 54(2):375--492, 1987.

\bibitem[Der09]{Der09}
U.~Derenthal.
\newblock Counting integral points on universal torsors.
\newblock {\em Int. Math. Res. Not. IMRN}, (14):2648--2699, 2009.

\bibitem[Der14]{Der14}
U.~Derenthal.
\newblock Singular del {P}ezzo surfaces whose universal torsors are
  hypersurfaces.
\newblock {\em Proc. Lond. Math. Soc. (3)}, 108(3):638--681, 2014.

\bibitem[DF14]{DF14}
U.~Derenthal and C.~Frei.
\newblock Counting imaginary quadratic points via universal torsors.
\newblock {\em Compos. Math.}, 150(10):1631--1678, 2014.

\bibitem[DHH{\etalchar{+}}15]{DHHKL15}
U.~Derenthal, J.~Hausen, A.~Heim, S.~Keicher, and A.~Laface.
\newblock Cox rings of cubic surfaces and {F}ano threefolds.
\newblock {\em J. Algebra}, 436:228--276, 2015.

\bibitem[DL10]{DL10}
U.~Derenthal and D.~Loughran.
\newblock Singular del {P}ezzo surfaces that are equivariant compactifications.
\newblock {\em Zap. Nauchn. Sem. S.-Peterburg. Otdel. Mat. Inst. Steklov.
  (POMI)}, 377(Issledovaniya po Teorii Chisel. 10):26--43, 241, 2010.

\bibitem[DL15]{DL15}
U.~Derenthal and D.~Loughran.
\newblock Equivariant {C}ompactifications of {T}wo-{D}imensional {A}lgebraic
  {G}roups.
\newblock {\em Proc. Edinb. Math. Soc. (2)}, 58(1):149--168, 2015.

\bibitem[FMT89]{FMT89}
J.~Franke, Yu.~I. Manin, and Yu. Tschinkel.
\newblock Rational points of bounded height on {F}ano varieties.
\newblock {\em Invent. Math.}, 95(2):421--435, 1989.

\bibitem[FP16]{FP16}
C.~Frei and M.~Pieropan.
\newblock O-minimality on twisted universal torsors and {M}anin's conjecture
  over number fields.
\newblock {\em Ann. Sci. \'Ec. Norm. Sup\'er. (4)}, 49(4):757--811, 2016.

\bibitem[Har77]{Har77}
R.~Hartshorne.
\newblock {\em Algebraic geometry}.
\newblock Springer-Verlag, New York-Heidelberg, 1977.
\newblock Graduate Texts in Mathematics, No. 52.

\bibitem[HBL25]{HBL25}
D.~R. Heath-Brown and D.~Loughran.
\newblock Manin's conjecture for quintic del {P}ezzo surfaces with a conic
  bundle structure.
\newblock arXiv:2506.02829v1, 2025.

\bibitem[HKL16]{HKL16}
J.~Hausen, S.~Keicher, and A.~Laface.
\newblock Computing {C}ox rings.
\newblock {\em Math. Comp.}, 85(297):467--502, 2016.

\bibitem[KK09]{KK09}
G.~Kapustka and M.~Kapustka.
\newblock Equations of log del {P}ezzo surfaces of index {$\leq 2$}.
\newblock {\em Math. Z.}, 261(1):169--188, 2009.

\bibitem[LST22]{LST22}
B.~Lehmann, A.~K. Sengupta, and S.~Tanimoto.
\newblock Geometric consistency of {M}anin's conjecture.
\newblock {\em Compos. Math.}, 158(6):1375--1427, 2022.

\bibitem[Mat87]{Mat87}
H.~Matsumura.
\newblock {\em Commutative Ring Theory}, volume~8 of {\em Cambridge Studies in
  Advanced Mathematics}.
\newblock Cambridge University Press, 1987.

\bibitem[Pey95]{Pey95}
E.~Peyre.
\newblock Hauteurs et mesures de {T}amagawa sur les vari\'et\'es de {F}ano.
\newblock {\em Duke Math. J.}, 79(1):101--218, 1995.

\bibitem[Sal98]{Sal98}
P.~Salberger.
\newblock Tamagawa measures on universal torsors and points of bounded height
  on {F}ano varieties.
\newblock {\em Ast\'erisque}, (251):91--258, 1998.

\bibitem[{Sta}26]{SP}
The {Stacks project authors}.
\newblock The stacks project, 2026.

\bibitem[Woo25]{Woo25}
K.~Woo.
\newblock Counting points on a family of degree one del {P}ezzo surfaces.
\newblock arXiv:2508.09391v1, 2025.

\end{thebibliography}

\end{document}